\documentclass[a4paper,reqno]{amsart}

\usepackage{times,euler}
\usepackage{amssymb}
\usepackage{a4wide}
\usepackage{pgf}
\usepackage{ao-matrix}
\usepackage{ao-math-opt}
\usepackage{ao-math-fields}
\usepackage{ao-math-symbols}
\usepackage{luh-colors}
\usepackage[colorlinks=true,linkcolor=LUH-blue,citecolor=MaPhy-green]{hyperref}
\usepackage[capitalize]{cleveref}
\usepackage[shortlabels]{enumitem}\setlist[enumerate]{label=\textup{(\arabic*)}}
\usepackage[ruled,boxed]{algorithm2e}\crefname{algocfline}{Algorithm}{Algorithms}

\newtheorem{lemma}{Lemma}
\newtheorem{theorem}{Theorem}
\newtheorem{proposition}{Proposition}
\theoremstyle{definition}
\newtheorem{example}{Example}
\newtheorem{definition}{Definition}
\theoremstyle{remark}
\newtheorem{remark}{Remark}

\let\A\setA
\let\dfn\define
\renewcommand\Im[1][m]{[#1]}

\newcommand\tsum{\textstyle\sum}
\newcommand\tiff{$\!\!{\iff}\!\!$\xspace}
\newcommand\fgcone{\cone\mkern1mu\set}
\newcommand\fgconv{\conv\mkern1mu\set}
\newcommand\intC{\set{0_Y} \cup \tint C}
\newcommand\hatC{\hat C}
\newcommand\hatH{\widehat H}
\newcommand\hatO{\widehat\Omega}
\newcommand\sd{\tilde x}
\newcommand\SD{\tilde X}
\newcommand\SR{\tilde R}
\newcommand\Kpm{K(X^\pm)}
\newcommand\Cz[1][H]{C\without{0_#1}}
\newcommand\Hz{H\without{0_H}}
\newcommand\Rmpz{\Rmp\without{0_{\R^m}}}
\newcommand\Rrpz{\Rrp\without{0_{\R^r}}}
\newcommand\Rmp{\R^m_+}
\newcommand\Rrp{\R^r_+}
\renewcommand\C{\mathcal C}
\newcommand\F{\mathcal F}
\newcommand\Ch{\C_h}
\newcommand\FR{\F(R^\pm)}
\newcommand\idH{\operatorname{id}_H}
\newcommand\Hyp{\mathcal H}
\newcommand\W{\mathcal W}
\newcommand\Hpm[1]{\Hyp(X^\pm,#1)}
\newcommand\Wpm[1]{\W(X^\pm,#1)}
\newcommand\Wpmh[1]{\W(X^\pm-h,#1)}
\newcommand\WSV{\W\tsb{SV}}
\newcommand\WKKT{\W^\textup{KKT}}
\newcommand\prodm{\sprod[\R^m]}
\newcommand\prodr{\sprod[\R^r]}
\newcommand\prodH{\sprod[H]}
\newcommand\normH{\norm[H]}
\newcommand\maximize[1][]{\!\ifx#1\empty
  \else\,#1\text-\fi\operatorname*{maximize}}
\newcommand\minimize[1][]{\!\ifx#1\empty
  \else\,#1\text-\fi\operatorname*{minimize}}
\newenvironment{OP}[1][]
{\ifx#1\empty\else\tag{#1}\fi\left\{\,\begin{aligned}}{\end{aligned}\right.}
\newcommand\GYM{\textup{GraefYounesMethod}}
\newcommand\Eff{\textup{Eff}}
\newcommand\WEff{\textup{WEff}}
\newcommand\CWEff{_{C\textup{-WEff}}}
\newcommand\RWEff{_{\Rrp\textup{-WEff}}}
\newcommand\dWEff{_{\diamond\textup{-WEff}}}
\newcommand\Scal{\textup{Scal}}
\newcommand\CScal{_{C\textup{-Scal}}}
\newcommand\RScal{_{\Rrp\textup{-Scal}}}
\newcommand\SV{\textup{SV}}
\newcommand\SVC{\SV_C}
\newcommand\SVMP[1]{\textup{(SVM$_{#1}$)}}
\newcommand\SVMW{\eqref{SVM_W2}\xspace}
\newcommand\flexp{\lfloor(n-1)/2\rfloor}

\DeclareMathOperator*\argmin{argmin}
\DeclareMathOperator\cone{cone}
\DeclareMathOperator\conv{conv}
\DeclareMathOperator\ext{ext}
\DeclareMathOperator\sign{sign}
\DeclareMathOperator\tint{int}
\DeclareMathOperator\tcl{cl}
\DeclareMathOperator\tbd{bd}

\begin{document}

\title[Exact Multi-Objective Optimization Data Reduction for Linear SVMs]
{Exact Multi-Objective Optimization Data Reduction\\
  for Hard-Margin Linear Support Vector Machines}

\newcommand\IfAM{Leibniz Universität Hannover\\
  Institute of Applied Mathematics\\Welfengarten 1\\30167 Hannover\\Germany}
\newcommand\ORCID{\hfil\break\hspace*{1.5em}\textsl{ORCID: }}

\author[C. Günther]{Christian Günther}
\address{Christian Günther\\\IfAM \ORCID 0000-0002-1491-4896}
\email{c.guenther@ifam.uni-hannover.de}
\urladdr{ifam.uni-hannover.de/cguenther}

\author[M.C. Steinbach]{Marc C. Steinbach}
\address{Marc C. Steinbach\\\IfAM \ORCID 0000-0002-6343-9809}
\email{mcs@ifam.uni-hannover.de}
\urladdr{ifam.uni-hannover.de/mcs}

\begin{abstract}
  This work focuses on the theoretical analysis and algorithmic treatment
  of hard-margin linear support vector machines (SVMs) in real Hilbert spaces.
  SVMs are supervised machine learning models
  used here for binary classification.
  The goal is to find the optimal linear classifier
  to separate data points from two different classes
  in a potentially high-dimensional feature space.
  Obtaining a linear classifier based on the maximum-margin hyperplane
  requires solving a primal or dual quadratic optimization problem.
  We propose discrete (and associated continuous)
  multi-objective optimization methods to reduce the number of data points
  and focus on the most essential points to obtain an optimal solution
  in primal or dual SVM problems.
  A key outcome will be the derivation of a
  Multi-Objective Optimization Data Reduction Approach
  for hard-margin linear SVMs.
  This exact, solution-preserving data reduction approach
  is expected to be particularly useful
  when the underlying dataset grows over time.
\end{abstract}



\date\today

\maketitle

\section{Introduction}

Technological advances have made increasingly large datasets available,
creating new opportunities to tackle complex problems
by machine learning techniques.
Machine learning develops and studies algorithms that learn from training data
and generalize to previously unseen data
(see, e.g., \cite{shalev2014understanding, mohri2018foundations}).
In supervised learning, the training data consist of labeled samples,
in which each input is paired with a known target value or class.
A learning algorithm uses these samples to choose a model
from a family of candidates, written $x \mapsto f_a(x)$,
where $a$ denotes the model parameter.
The resulting optimal model, $x \mapsto f_{a^*}(x)$,
can then be used to predict target values for new inputs.
In least-squares regression, the targets are numerical;
in classification, they are class labels.
Least-squares regression and classification are examples
of supervised learning tasks,
each formulated as an optimization problem
for estimating the optimal model parameters.
In many applications, solving these problems requires large-scale optimization.
The challenge is particularly acute in uncertain environments,
where the data may change substantially over time.
Developing effective methods for the specific
large-scale optimization setting is therefore essential.

One promising strategy is exact, solution-preserving data reduction:
selecting a small subset of the data whose associated optimization problem
has the same optimal solution as the original problem on the full dataset.
The main focus in this paper will be on
exact data reduction in supervised learning,
specifically for Support Vector Machines (SVMs),
which are widely used for classification
(see, e.g., \cite{vapnik74, cortes1995support, trommer2017beitrag,
  strasdat2023duality, shalev2014understanding, mohri2018foundations}).
In binary classification, an SVM seeks a decision boundary
that separates data points from two classes with the largest possible margin.
The boundary is a hyperplane in the feature space,
which may be high-dimensional or even infinite-dimensional.
When the classes are strictly linearly separable in that space,
finding the maximum-margin hyperplane amounts to
solving a primal or dual quadratic optimization problem.
Specifically, our work focuses on the
theoretical analysis and algorithmic treatment
of hard-margin linear SVMs in real Hilbert spaces.
We propose discrete (and associated continuous)
multi-objective optimization methods to reduce the number of data points
and focus on the most essential points to obtain an optimal solution
in primal or dual SVM problems.
A key outcome will be the derivation of a
\emph{Multi-Objective Optimization Data Reduction Approach (MODRA)}
and of a \emph{Vector Optimization Data Reduction Approach (VODRA)}
for hard-margin linear SVMs.

Prior approaches to exact data reduction for SMVs
with a solution-preservation guarantee,
such as \cite{ogawa2013safe, wang2014scaling},
use variational inequalities, for instance,
rather than tools from multi-objective optimization or vector optimization.
Other related approaches based on so-called coresets typically seek a smaller,
often weighted, subset of the dataset
that preserves the objective or its optimizer
merely in an approximate sense;
these methods have been studied for SVMs, among other problems
(see, e.g., \cite{baykal2017training,tukan2021coresets}).

The remainder of this article is structured as follows.
In \cref{sec:prelimaries}, we introduce basic concepts and notation
of multi-objective and vector optimization.
We also present classical algorithms for computing the set of (weakly)
efficient solutions to vector problems with a finite feasible set.
Specifically, we will rely on the Graef--Younes method with a presorting phase
based on strongly cone-monotone sorting functions,
as proposed in \cite{Guenther18}.
\Cref{sec:SVMs} is devoted to the study
of classical hard-margin linear SVMs.
We analyze the properties of these problems and their solutions,
with a special focus on Karush--Kuhn--Tucker theory
and Lagrangian duality theory.
The main part, \cref{sec:VODRAandMODRA},
presents exact data reduction for hard-margin linear SVMs.
After reformulating the SVM problem in terms of strictly separating normals,
we investigate the properties of the polyhedral convex cone
underlying the data reduction problem.
We then formulate the associated vector-optimization
and multi-objective optimization problems for data reduction
and examine the relationships between them,
with particular attention to their sets of weakly efficient solutions.
Using tools from vector and multi-objective optimization,
we establish the main theoretical results
that underpin the proposed data reduction approaches.
Because the polyhedral convex cone in the vector-optimization formulation
depends on the position of the origin,
we also study how shifts of the data affect both the data reduction approaches
and the solution of the hard-margin linear SVM.
Finally, we present the MODRA and VODRA algorithms,
discuss their computational complexity,
and consider ways to improve their efficiency,
including methods for computing the extreme rays of the polyhedral convex cones
that arise in the data reduction problems.
We end the paper with some concluding remarks and future research directions.

\section{Preliminaries}
\label{sec:prelimaries}

Consider a real Hilbert space $H$ endowed with the inner product
$\prodH{}{}$ and the induced norm $\normH{}$.
We denote the topological interior, boundary and closure of a set $\Omega$
by $\tint \Omega$, $\tbd \Omega$ and $\tcl \Omega$, respectively,
the nonnegative real numbers by~$\R_+$,
and the natural numbers (including zero) by $\N$.
For any $m \in \N$, let $\Im \dfn \set{1, \dots, m}$ (with $\Im[0] = \0$).
We call a nonempty subset $C$ of a real vector space $V$ a \emph{cone}
if $\alpha v \in C$ for every $v \in C$ and every $\alpha \ge 0$.
We call a cone $C$ \emph{nontrivial} if $C \ne \set{0_V}$ and $C \ne V$,
\emph{solid} if its affine hull is $V$,
and \emph{pointed} if $\ell(C) = \set{0}$
where $\ell(C) \dfn -C \cap C$ denotes the \emph{lineality space} of $C$
and $0_V$ the origin of $V$.
The convex \emph{conical hull} of $\Omega \subseteq V$ is
\begin{equation*}
  \cone(\Omega)
  \dfn
  \Defset{\sum_{i \smash{\in \Im}} \alpha_i v_i}
  {m \in \N, \, \alpha_i \ge 0, \, v_i \in \Omega}
  \qtext{(with $\cone(\0) = \set{0_V}$)}.
\end{equation*}
The \emph{dual cone} of any subset $C$ in a real inner product space $V$
is the closed convex cone
\begin{equation*}
  C^* \dfn \defset{u \in V}{\forall v \in C\: \sprod[V]{u}{v} \ge 0}.
\end{equation*}

Given a nonempty feasible set $\Omega$ in the real Hilbert space $H$,
a nontrivial pointed convex cone $C$ in another real normed space $Y$
and an objective function $f\: \Omega \to Y$,
we consider the following \emph{vector optimization problem:}
\begin{equation*}
  \label{VOP}
  \begin{OP}[VOP]
    &\minimize[C] && f(x)\\
    &\st && x \in \Omega.
  \end{OP}
\end{equation*}
The special case with $Y = \R^m$ and $C = \Rmp$
(where $\Rmp$ denotes the nonnegative orthant),
known as a \emph{multi-objective optimization problem (MOP)},
is of particular interest.
In the sequel, we use the general term vector optimization unless
we refer specifically to the case of multi-objective optimization.
The minimization is to be understood
with respect to the partial order relation $\le_C$ that $C$ induces on $Y$,
where $y \le_C \_y$ is defined as $y \in \_y - C$ for any $y, \_y \in Y$.
For notational convenience, we define two further relations,
$y \lneq_C \_y$ as $y \in \_y - \Cz[Y]$ and
$y <_C \_y$ as $y \in \_y - \tint C$.

The relevant types of solutions to \eqref{VOP}
are characterized by the following definitions;
see, e.g., \cite{Jahn2011}.

\begin{definition}[Efficiency]
  \label{def:Eff}
  A point $\_x \in \Omega$ is called a
  \emph{Pareto efficient solution} of \eqref{VOP}
  if there is no $x \in \Omega$ such that $f(x) \lneq_C f(\_x)$.
  The set of all Pareto efficient solutions of \eqref{VOP}
  is denoted by $\Eff(\Omega \mid f, C)$.
\end{definition}

\begin{definition}[Weak efficiency]
  \label{def:wEff}
  A point $\_x \in \Omega$ is called a
  \emph{weakly Pareto efficient solution} of \eqref{VOP}
  if there is no $x \in \Omega$ such that $f(x) <_C f(\_x)$.
  The set of all weakly Pareto efficient solutions of \eqref{VOP}
  is denoted by $\WEff(\Omega \mid f, C)$.
\end{definition}

Note that $\Eff(\Omega \mid f, C) \subseteq \WEff(\Omega \mid f, C)$,
and if $\tint C = \0$, then $\WEff(\Omega \mid f, C) = \Omega$.
If $C$ is a nontrivial solid convex cone,
then $\hatC \dfn \intC$ is a nontrivial solid pointed convex cone
and we have $\Eff(\Omega \mid f, \hatC) = \WEff(\Omega \mid f, C)$.

Assuming that $\Omega$ is a nonempty finite set in $H$,
the procedure given in \cref{alg:GYalg},
known in the literature as Graef--Younes reduction method
(see \cite{jahn2006graef}, \cite[Sec.\ 12.4]{Jahn2011}),
can be used to generate a set $\hatO \subseteq H$
with the property $\Eff(\Omega \mid f, C) \subseteq \hatO \subseteq \Omega$.

\begin{algorithm}
  \label{alg:GYalg}
  \caption{Graef--Younes reduction method: function $\GYM(A, C)$}
  \KwIn{A nontrivial pointed convex cone $C \subseteq Y$
    and the set $A = f[\Omega] = \set{a^1, \dots, a^p}$.}
  $B \gets \set{a^1}$\;
  \For{$k \gets 2$ \KwTo $p$}{
    \If{$a^k \notin B + C$}{
      $B \gets B \cup \set{a^k}$\;
    }
  }
 $\hatO \gets \Inv f[B]$\;
  \KwOut{The set $\hatO$ with the property
    $\Eff(\Omega \mid f, C) \subseteq \hatO \subseteq \Omega$.}
\end{algorithm}

In the following we are interested in computing
$\Eff(\Omega \mid f, C)$ and $\WEff(\Omega \mid f, C)$.
To this end, note that the result of the Graef--Younes method
depends on the ordering of $A$
and recall that a function $\varphi\: A \to \R$
defined on a nonempty set $A \subseteq Y$ is called
\begin{itemize}
\item \emph{strongly $C$-increasing} if for all $y, \_y \in A$
  with $y \lneq_C \_y$ we have $\varphi(y) < \varphi(\_y)$.
\item \emph{strictly $C$-increasing} if for all $y, \_y \in A$
  with $y <_C \_y$ we have $\varphi(y) < \varphi(\_y)$.
\end{itemize}
Obviously, for $0_Y \notin \tint C$ we have $\tint C \subseteq \Cz[Y]$,
hence any strongly $C$-increasing function is strictly $C$-increasing.
Note that a function is strongly $\hatC$-increasing
(with $\hatC = \intC$)
if and only if it is strictly $C$-increasing.

Let us recall the Graef--Younes method with presorting for computing
$\Eff(\Omega \mid f, C)$ for a finite set $\Omega$,
\cref{alg:GYalgEff}, as proposed by Günther and Popovici \cite{Guenther18}.

\begin{algorithm}
  \label{alg:GYalgEff}
  \caption{Graef--Younes method with presorting for $\Eff(\Omega \mid f, C)$}
  \KwIn{A nontrivial pointed convex cone $C \subseteq Y$,
    the set $A = f[\Omega] = \set{a^1, \dots, a^p}$
    and a strongly $C$-increasing function $\varphi\: A \to \R$.}
  \tcc{Phase 1: Presorting}
  Compute an enumeration $A = \set{a^{j_1}, \dots, a^{j_p}}$ such that
  $$
  \varphi(a^{j_1}) \le \dots \le \varphi(a^{j_p});
  $$
  \\
  \tcc{Phase 2: Graef-Younes reduction method}
  $\hatO \gets \GYM(\set{a^{j_1}, \dots, a^{j_p}}, C)$\;
  \KwOut{The set $\hatO = \Eff(\Omega \mid f, C)$.}
\end{algorithm}

The Graef--Younes method can similarly be applied to the cone $\hatC = \intC$
in order to compute $\WEff(\Omega \mid f, C)$
for a set $\Omega$ with finite cardinality $\card\Omega$.
In this case, one needs a strictly $C$-increasing
(or equivalently, strongly $\hatC$-increasing) function $\varphi\: A \to \R$.

\begin{remark}
  \label{rem:complexityGYmethod}
  Note that the Graef--Younes method with presorting is an
  output sensitive method: its runtime depends on the result $\hatO$.
  If the number of elementary operations to evaluate any pairwise comparison of
  two elements $y, \_y \in Y$ with respect to $\le_C$ has a global upper bound,
  and $\varphi(a)$ can be computed in constant time for all $a \in f[\Omega]$,
  then \cref{alg:GYalgEff} has worst-case complexity
  $O(\card\Omega \log\card\Omega + \card\hatO \, \card\Omega)$.
  In particular, assuming that $Y = \R^m$, one has worst-case complexity
  $O(\card\Omega \log\card\Omega + q m \card\hatO \, \card\Omega)$
  if $C \subseteq Y$ is a finitely generated cone with $q$ generators,
  and one has
  $O(\card\Omega \log\card\Omega + m \card\hatO \, \card\Omega)$
  for $C = \Rmp$ \cite{Guenther18}.
\end{remark}

\section{Hard-Margin Linear Support Vector Machines}
\label{sec:SVMs}

In the sequel we develop a new data reduction method
for hard-margin linear support vector machines (SVMs)
in real (possibly infinite-dimensional) Hilbert spaces.
Given a set of data points that is partitioned into two classes,
the goal is to decide to which class a new data point
(vector of \emph{features}) belongs.
The original SVM algorithm to solve this task was developed by
Vapnik and Chervonenkis \cite{vapnik74} in 1974.

Consider a \emph{training dataset} $X = \set{x_1, \dots, x_m}$
in the Hilbert space $H$ along with \emph{labels} $y_i$ in $\set{-1, +1}$
that indicate to which class each point $x_i$ belongs.
Define
\begin{equation*}
  X^+ \dfn \defset{x_i \in X}{y_i = +1} \qtextq{and}
  X^- \dfn \defset{x_i \in X}{y_i = -1}.
\end{equation*}
Assume that both $X^+$ and $X^-$ are nonempty.
We wish to find the \emph{maximum-margin hyperplane}
that separates the subsets $X^+$ and $X^-$.
That hyperplane is defined so that its distance
to the nearest points $x_i$ from either subset is maximized.
Thus, we seek a (suitably scaled) pair $(w, b)$ in $H \x \R$ such that
$\prodH{x_i}{w} - b \ge +1$ if $y_i = +1$,
$\prodH{x_i}{w} - b \le -1$ if $y_i = -1$,
and the distance $2 / \normH w$ between the two hyperplanes defined by
$\prodH{x_i}{w} - b = \pm 1$ is maximal.
Using signed data points $\sd_i \dfn y_i x_i$,
the map $F \in L(H, \R^m)$ defined as
$F w \dfn (\prodH{\sd_i}{w})_{i \in \Im}$
and the vector $e \dfn (1, \dots, 1)\tp \in \R^m$,
we equivalently minimize the norm of $w$:
\begin{equation*}
  \label{SVM}
  \begin{OP}[SVM$\tsb{primal}^H$]
    &\minimize_{(w, b) \in H \x \R} && \frac12 \normH{w}^2 \\
    &\st && F w - b y - e \in \Rmp.
  \end{OP}
\end{equation*}

\begin{remark}
  A finite-dimensional space $H$ would suffice
  for our linear classification problem.
  Nevertheless, we allow $H$ to be infinite dimensional to allow
  for a direct generalization to nonlinear classfication problems
  via the so-called \emph{kernel trick}.
  Brief\/ly, in this case $H$ is a so-called
  \emph{Reproducing Kernel Hilbert Space},
  a function space over $X$ such that evaluating any $f \in H$ at $x \in X$
  is a bounded linear functional given by a
  \emph{reproducing kernel} $K_x \in H$ as $f(x) = \prodH{f}{K_x}$.
  This is important in statistical learning theory
  because so-called \emph{representer theorems}
  ensure that computations remain finite-dimensional;
  see, e.g., \cite{Schoelkopf_Herbrich_Smola:2001}.
  Indeed, we will later restrict our theoretical study to a finite-dimensional
  closed linear subspace of $H$ (see \cref{rem:HfiniteDim}).
\end{remark}

\begin{remark}
  \label{rem:SVM_solution}
  Note that \eqref{SVM} is a convex quadratic minimization problem
  with finitely many affine linear inequality constraints,
  and that any pair $(w, b)$ from the feasbile set
  \begin{equation*}
    S \dfn \defset{(w, b) \in H \x \R}{F w - b y - e \in \Rmp}
  \end{equation*}
  provides a strict separation of the datasets $X^+$ and $X^-$
  based on the hyperplane $w^T x = b$.
\end{remark}

Let $\set{e_k}_{k \in \Im}$ denote the canonical basis of $\R^m$.
For any $(w, b)$ in $H \x \R$, define the active index sets
(with each `$\pm$' denoting the two associated cases)
\begin{align*}
  \A(w, b)
  &\dfn \defset{k \in \Im}{\prodm{e_k}{F w - b y - e} = 0}, \\
  \A^\pm(w, b)
  &\dfn \defset{k \in \A(w, b)}{y_k = \pm1}.
\end{align*}
Moreover, for any $w \in H$, define the index sets of support vectors
\begin{align*}
  \A^\pm(w)
  &\dfn \defset{i \in \Im}{\pm x_i \in \argmin_{x \in X^\pm} \prodH{w}{x}},
  &\A(w) &\dfn \A^+(w) \cup \A^-(w).
\end{align*}
If $(w, b) \in S$ and $\A^\pm(w, b) \ne \0$
(e.g., if $(w, b)$ solves \eqref{SVM}), then
\begin{align*}
  \A^\pm(w, b) &= \A^\pm(w),
  & \A(w, b) &= \A(w).
\end{align*}
In terms of SVM theory,
if $(w^*, b^*)$ solves \eqref{SVM}, then $x_i$, $i \in \A^+ (w^*)$,
are called \emph{support vectors of class 1 ($+$)} for \eqref{SVM},
while $x_j$, $j \in \A^- (w^*)$,
are called \emph{support vectors of class 2 ($-$)} for \eqref{SVM}.

\begin{lemma}
  \label{lem:SVMhasUniqueSolution}
  If the feasible set $S$ of \eqref{SVM} is nonempty,
  then \eqref{SVM} has a unique global minimizer.
\end{lemma}

\begin{proof}
  Let $(\tilde w, \tilde b) \in S$.
  Note that $S$ is weakly closed, since it is closed and convex.
  The ball
  \begin{equation*}
    B \dfn \defset{w \in H}{\normH{w}^2 \le \normH{\tilde w}^2}
  \end{equation*}
  is weakly compact in $H$ due to the weak compactness of the norm ball.
  Thus, the nonempty set
  \begin{equation*}
    \tilde S \dfn S \cap (B \x \R)
  \end{equation*}
  is weakly closed in $H \x \R$ as an intersection of weakly closed sets.
  Since $w \mapsto \prodH{x_i}{w}$ is continuous and linear,
  it is also weakly continuous and hence
  attains its minimum on $B$ by the Weierstrass theorem.
  Thus, $\tilde S$ is bounded in $H \x \R$ and hence weakly compact.
  Now, the objective $\frac12 \normH{w}^2$ is convex and continuous
  and hence also weakly lower semi-continuous.
  Again by the Weierstrass theorem, it therefore
  attains its minimum on the nonempty weakly compact set $\tilde S$.
  Of course, any $(w,b) \in S \setminus \tilde S$
  is dominated by $(\tilde w, \tilde b)$.

  Assume that $(w_1,b_1)$ and $(w_2,b_2)$ are optimal solutions of \eqref{SVM}.
  Since the feasible set $S$ is convex
  and the objective is strictly convex on $H$,
  we must have $w_1 = w_2 \enifed w^*$.
  By \cref{lem:opt_parameters} below,
  the normal vector $w^*$ uniquely determines the scalar $b^*$,
  which implies $b_1 = b_2$.
  Thus, \eqref{SVM} has a unique minimizer.
\end{proof}

The model function for classification based on \eqref{SVM}
is $y = f_{w, b}(x) \dfn \sign(\prodH{w}{x} - b)$
with $x$ as vector of features and $y$ as predicted label.
Using the optimal parameters $(w^*, b^*)$ of \eqref{SVM},
one has the linear \emph{classifier} $x \mapsto f_{w^*, b^*}(x)$.

\begin{figure}
  \centering
  \scalebox{0.6375}{\input{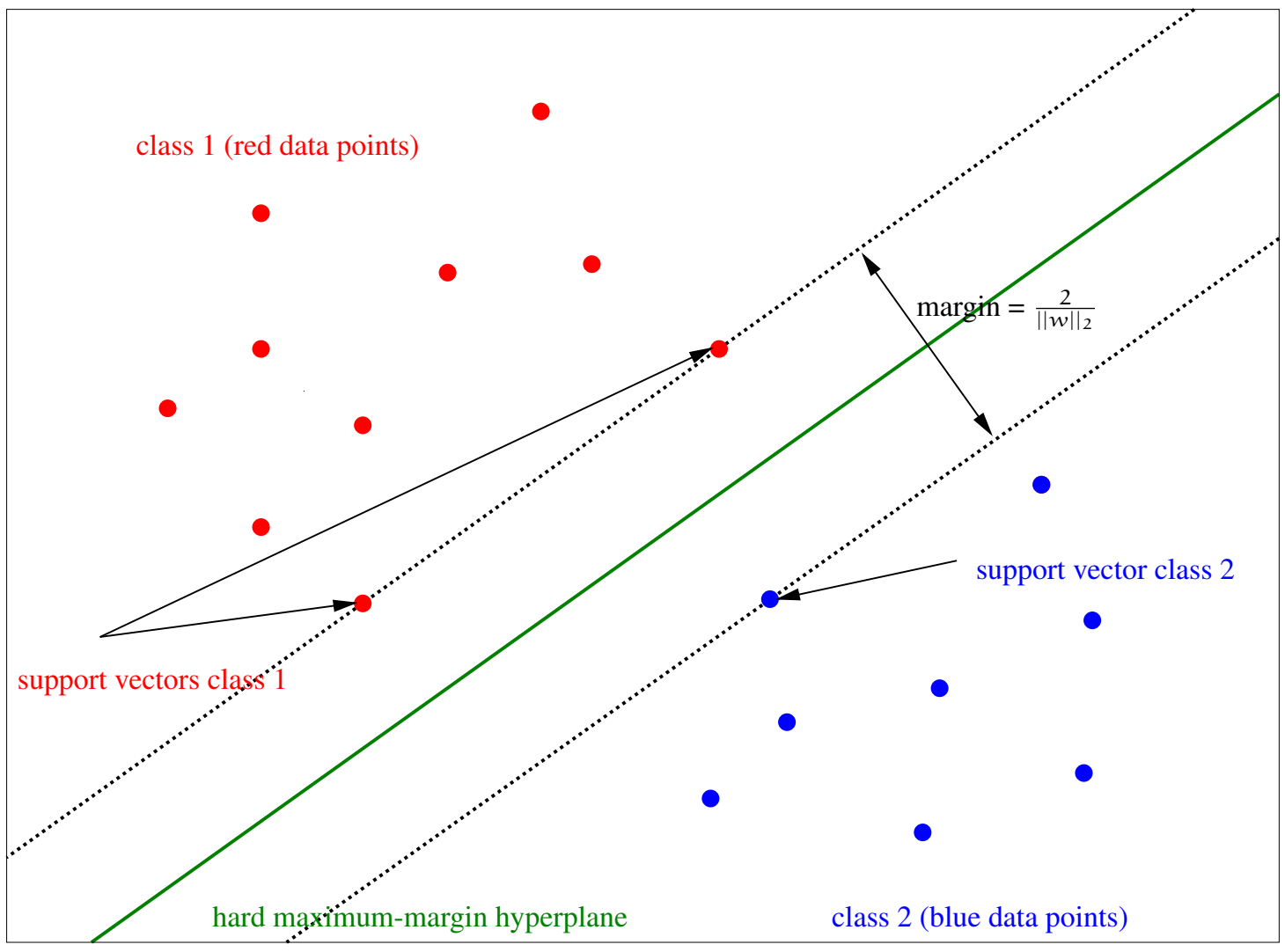}}
  \caption{Hard-margin linear Support Vector Machine in $\R^2$}
  \label{fig:SVM}
\end{figure}

In the following lemma, we discuss the validity of
standard Constraint Qualifications for the SVM problem \eqref{SVM}
and state the Karush--Kuhn--Tucker (KKT) optimality conditions.

\begin{lemma}
  \label{lem:opt_parameters}
  If the feasible set $S$ of \eqref{SVM} is nonempty,
  then the Slater Constraint Qualification (SCQ) holds,
  and the Mangasarian--Fromovitz Constraint Qualification (MFCQ)
  holds at every feasible point.
  Suppose that $(w^*, b^*)$ solves  \eqref{SVM}.
  Then, there exists a dual vector $\alpha^* \in \R^m$
  such that $(w^*, b^*, \alpha^*)$ satisfies the KKT conditions:
  \begin{align*}
    w^* &= F\tp \alpha^*, & (w^*, b^*) & \in S,
    &\prodm{y}{\alpha^*} &= 0,
    &\alpha^* &\in \Rmp,
    &\prodm{\alpha^*}{F w^* - b^* y - e} &= 0.
  \end{align*}
  Moreover, every dual vector $\alpha^*$ is a global maximizer
  of the dual problem, and $\alpha^* \ne 0_{\R^m}$.
  In particular, any $j \in \A(w^*)$
  (e.g., $j \in \Im$ with $\alpha_j^* > 0$) satisfies
  $b^* = \prodH{x_j}{w^*} - y_j$.
\end{lemma}

\begin{proof}
  Take any feasible point $(w, b) \in S$. Then,
  $(\_w, \_b) \dfn 2 (w, b) \in H \x \R$ is a Slater point and
  $(w, b)$ itself is an interior direction at $(w, b)$ in the sense of MFCQ:
  \begin{gather*}
    F \_w - \_b y - e = 2 (F w - b y - e) + e
    \in \Rmp + \tint\Rmp = \tint\Rmp, \\
    \nabla (F w - b y - e) \tp (w, b) = F w - b y
    \in e + \Rmp \subset \tint\Rmp.
  \end{gather*}
  Suppose that $(w^*, b^*)$ solves \eqref{SVM}.
  Under SCQ or MFCQ it is well-known
  that there exists a multiplier $\alpha^* \in \R^m$
  such that $(w^*, b^*, \alpha^*)$ satisfies the KKT conditions.
  The stated KKT conditions are readily derived from the Lagrangian
  \begin{equation*}
    L\: H \x \R \x \R^m \to \R,
    \quad
    L(w, b, \alpha)
    \dfn
    \frac12 \normH{w}^2 - \prodm{\alpha}{F w - b y - e}.
  \end{equation*}
  Due to the convexity of \eqref{SVM},
  $(w^*, b^*, \alpha^*)$ is a saddle-point of the Lagrangian,
  hence $\alpha^*$ is a global maximizer of the dual problem
  (see also \cref{rem:Duality_KKT_CQ}).
  To prove $\alpha^* \ne 0_{\R^m}$, assume that $\alpha^* = 0_{\R^m}$.
  Then, by the first KKT condition we conclude $w^* = F\tp 0_{\R^m} = 0_H$,
  which means that $(0_H, b^*)$ solves \eqref{SVM}.
  In particular, $(0_H, b^*)$ would be feasible,
  hence $b^* y  = F w^* - b^* y \in e + \Rmp \subseteq \tint\Rmp$,
  which is a contradiction since $X^+ \ne \0 \ne X^-$.
  Thus, $\alpha_j^* > 0$ for some $j \in \Im$.
  For any $j \in \A(w^*)$ we have $\prodH{\sd_j}{w^*} - b^* y_j - 1 = 0$,
  or equivalently, $\prodH{x_j}{w^*}  - y_j = b^*$.
\end{proof}

\begin{remark}
  \label{rem:Duality_KKT_CQ}
  Let us summarize further important properties
  of the primal and dual SVM problems,
  still assuming that the primal feasible set $S$ is nonempty:
  \begin{itemize}
  \item For any convex NLP with \emph{affine linear} constraints, SCQ holds iff
    MFCQ holds at some feasible point, equivalently at all feasible points.
    Moreover, in place of SCQ or MFCQ the \emph{relaxed SCQ} $S \ne \0$
    already gives all further results in \cref{lem:opt_parameters}.
  \item According to Lagrangian duality theory,
    \eqref{SVM} is equivalent to
    \begin{equation*}
      \label{LagrangeP}
      \tag{$P$}
      \begin{OP}
        &\minimize_{(w, b) \in H \x \R}
        && \psi_P(w,b) \dfn \sup_{\alpha \in \Rmp} L(w, b, \alpha),
      \end{OP}
    \end{equation*}
    while the dual problem \eqref{SVM_dual_h} (see below) is equivalent to
    \begin{equation*}
      \label{LagrangeD}
      \tag{$D$}
      \begin{OP}
        &\maximize_{\alpha \in \Rmp}
        && \psi_D(\alpha) \dfn \inf_{(w, b) \in H \x \R} L(w, b, \alpha).
      \end{OP}
    \end{equation*}
    Moreover, $S \ne \0$ implies that \emph{strong duality} holds
    for \eqref{LagrangeP} and \eqref{LagrangeD},
    \begin{equation*}
      \gamma_P \dfn \inf_{(w, b) \in H \x \R} \psi_P(w,b)
      =
      \sup_{\alpha \in \Rmp} \psi_D(\alpha) \enifed \gamma_D.
    \end{equation*}
  \item The Linear Independence Constraint Qualification (LICQ)
    does not necessarily hold at $(w^*, b^*)$.
    Thus, $\alpha^*$ is not necessarily unique, but the dual optimal set
    $\defset{\alpha \in \R^m}{(w^*, b^*, \alpha) \text{ is a KKT point}}$,
    a closed polyhedron, is bounded by MFCQ.
    Strict complementary can be violated at its boundary
    (see \cref{ex:toy_example}).
  \item Due to the convexity of \eqref{LagrangeP} and the validity of SCQ,
    for any $(w^*, b^*) \in S$, the following statements are equivalent:
    \begin{itemize}[$\bullet$]
    \item $(w^*, b^*)$ solves \eqref{LagrangeP}.
    \item $\exists\, \alpha^* \in \R^m\: (w^*, b^*, \alpha^*)$ is a KKT point.
    \item $\exists\, \alpha^* \in \R^m\: (w^*, b^*, \alpha^*)$
      is a saddle-point of the Lagrangian $L$.
    \item $(w^*, b^*)$ solves \eqref{LagrangeP},
      $\alpha^*$ solves \eqref{LagrangeD}
      and strong duality $\gamma_P = \gamma_D$ holds.
    \end{itemize}
    Thus, the KKT conditions are sufficient
    for primal and dual global optimality.
  \end{itemize}
\end{remark}

\color{black}\vspace{-1ex}
\begin{remark}
  Note that the transpose map $F\tp \in L(\R^m, H)$ is simply given as
  \begin{equation*}
    F\tp \alpha = \sum_{i \in \Im} \alpha_i \sd_i.
  \end{equation*}
\end{remark}

Using the symmetric positive semidefinite matrix
$\Phi \dfn \bigl( \prodH{\sd_i}{\sd_j} \bigr)_{i, j \in \Im} = F F\tp$,
the dual problem associated with \eqref{SVM} reads:
\begin{equation*}
  \label{SVM_dual_h}
  \begin{OP}[SVM$\tsb{dual}$]
    &\maximize_{\alpha \in \R^m} &&
    \prodm{e}{\alpha} - \frac12 \prodm{\alpha}{\Phi \alpha} \\
    &\st && \alpha \in \Rmp, \\
    &&& \prodm{y}{\alpha} = 0.
  \end{OP}
\end{equation*}

Next, we reformulate \eqref{SVM} using \cref{lem:opt_parameters},
as follows:
\begin{equation*}
  \label{SVM_primal_h}
  \begin{OP}[SVM$\tsb{primal}$]
    &\minimize_{(\alpha, b) \in \R^m \x \R} &&
    \frac12 \prodm{\alpha}{\Phi \alpha} \\
    &\st && \alpha \in \Rmp, \\
    &&& \Phi \alpha - b y - e \in \Rmp.
  \end{OP}
\end{equation*}

\begin{lemma}
  \label{lem:equivalence_svm_and_svm_primal}
  The problems \eqref{SVM} and \eqref{SVM_primal_h}
  are equivalent in the sense that
  $(\alpha^*, b^*)$ is a minimizer of \eqref{SVM_primal_h} if and only if
  $(F\tp \alpha^*, b^*)$ is the unique minimizer of \eqref{SVM}.
\end{lemma}

\begin{proof}
  Letting $w \dfn F\tp \alpha$ gives $F w = \Phi \alpha$
  and $\normH{w}^2 = \prodm{\alpha}{\Phi \alpha}$
  for any $\alpha \in \R^m$ since $\Phi = F F\tp$.
  The claim follows readily with \cref{lem:opt_parameters}.
\end{proof}

From now on, we denote by $\A(\alpha, b)$
the active index set $\A(w, b)$ with $w = F\tp \alpha$,
and similarly for $\A^\pm(\alpha, b)$,  $\A(\alpha)$,  $\A^\pm(\alpha)$.
The next lemma states component-wise optimality conditions
for \eqref{SVM} and \eqref{SVM_dual_h} in terms of these index sets.

\begin{lemma}
  \label{lem:opt_parameters_SV}
  Suppose that $(w^*, b^*)$ is the minimizer of \eqref{SVM}
  and $\alpha^*$ is a maximizer of \eqref{SVM_dual_h}.
  Then,
  \begin{align*}
    w^*
    &= \sum_{i \in \A(\alpha^*)} \alpha^*_i \sd_i,
      \qquad \prodm{y}{\alpha^*} = \sum_{i \in \A(\alpha^*)} y_i \alpha^*_i = 0,
      \qquad \alpha^* \in \Rmpz, \\
    \alpha_i^*
    &= 0 \text{ for all } i \notin \A(\alpha^*),
      \qquad \alpha^*_i > 0
      \text{ for some } i \in \A^+(\alpha^*)
      \text{ and some } i \in \A^-(\alpha^*), \\
    b^*
    &= -y_i + \sum_{j \in \A(\alpha^*)} y_i \prodH{\sd_i}{\sd_j} \alpha_j^*
     \text{ for all } i \in \A(\alpha^*).
  \end{align*}
\end{lemma}

\begin{proof}
  This is immediate from \cref{lem:opt_parameters}
  and \cref{lem:equivalence_svm_and_svm_primal}.
  Note that $\alpha_i^* = 0$ for all $i \notin \A(\alpha^*)$
  combined with $\prodm{y}{\alpha^*} = 0$ imply that
  $\alpha^*_i  > 0$ for some $i \in \A^+(\alpha^*)$
  and some $i \in \A^-(\alpha^*)$, since otherwise
  $\prodm{y}{\alpha^*} = \sum_{i \in \A^+(\alpha^*)} \alpha^*_i > 0$ or
  $\prodm{y}{\alpha^*} = \sum_{i \in \A^-(\alpha^*)} -\alpha^*_i < 0$.
\end{proof}

Note that a solution $(\alpha^*, b^*)$ of \eqref{SVM_primal_h}
together with $w^* \dfn \sum_{i \in \A(\alpha^*)} \alpha^*_i \sd_i$
also satisfies the necessary conditions stated in \cref{lem:opt_parameters_SV}.

The model function based on \eqref{SVM_primal_h} (or \eqref{SVM_dual_h}) is
\begin{equation*}
  y = f_{\alpha, b}(x) =
  \sign\bigl( \tsum_{j \in \Im} \alpha_j^* \prodH{\sd_j}{x} - b^* \bigr)
\end{equation*}
with $x$ as vector of features and $y$ as predicted label.
Using the optimal parameters $(\alpha^*, b^*)$ of \eqref{SVM_primal_h},
one has the linear classifier $x \mapsto f_{\alpha^*, b^*}(x)$.

\begin{example}
  \label{ex:toy_example}
  Consider $m = 4$ labeled data points in $H = \R^2$:
  \begin{align*}
    (x_1, y_1) & = ((-1,-1), +1), & (x_2, y_2) & = ((-1,+1), +1),\\
    (x_3, y_3) & = ((+1,+1), -1), & (x_4, y_4) & = ((+1,-1), -1).
  \end{align*}
  According to \cref{lem:opt_parameters},
  a KKT point $(w^*, b^*, \alpha^*) \in H \x \R \x \R^m$
  satisfies the following conditions:
  \begin{align}
    \label{eq:alp-stat}
    w^* &= \alpha^*_1 x_1 + \alpha^*_2 x_2 - \alpha^*_3 x_3 - \alpha^*_4 x_4, \\
    \label{eq:alp-compl}
    0 &= \alpha^*_1 + \alpha^*_2 - \alpha^*_3 - \alpha^*_4, \\
    \notag
    0 &= \alpha^*_1 (\prodH{w^*}{+x_1} - b^* - 1), \\
    \notag
    0 &= \alpha^*_2 (\prodH{w^*}{+x_2} - b^* - 1), \\
    \notag
    0 &= \alpha^*_3 (\prodH{w^*}{-x_3} + b^* - 1), \\
    \notag
    0 &= \alpha^*_4 (\prodH{w^*}{-x_4} + b^* - 1), \\
    \label{eq:alp-pos}
    0 &\le \alpha^*_1, \alpha^*_2, \alpha^*_3, \alpha^*_4.
  \end{align}
  Put $w^* \dfn (-1,0)$ and $b^* \dfn 0$. Then,
  $y_3 x_3 = y_1 x_1$, $y_4 x_4 = y_2 x_2$ and
  \begin{equation*}
    \prodH{w^*}{y_i x_i} - b^* y_i - 1 = 0 \qtextq{for} i = 1, 2, 3, 4.
  \end{equation*}
  Thus, all four data points are SVM support vectors.
  It remains that $\alpha^* \in \R^4_+$ has to satisfy
  \eqref{eq:alp-stat}, \eqref{eq:alp-compl} and \eqref{eq:alp-pos}.
  From this we easily compute the dual optimal set
  as a line segment in $\R^4$,
  \begin{align*}
    \argmin_{\alpha \in \R^4_+} \psi_D(\alpha)
    &= \Defset{\alpha \in \R^4_+}{
      \rmat[4]{
        1 & 1 & 1 & 1 \\
        -1 & 1 & -1 & 1 \\
        1 & 1 & -1 & -1
      } \alpha = \col(c){1 \\ 0 \\ 0}}
    = \bigl[ \tfrac12 (0, 1, 1, 0), \tfrac12 (1, 0, 0, 1) \bigr].
  \end{align*}
  Note that LICQ does not hold at $(w^*, b^*)$.
  Indeed, all inequality constraints are active at $(w^*, b^*)$
  since all data points are SVM support vectors.
  Clearly, the four associated gradients $(y_i x_i, -y_i)$
  are linearly dependent in $\R^3$.
  Finally, strict complementary $\alpha^* > 0$
  holds inside the above line segment but not at the two endpoints.
\end{example}

\begin{remark}
In general, LICQ is violated at any $(w,b) \in S$
where $1 + \dim H < \card{\A(w, b)}$.
\end{remark}

\begin{remark}
  \label{rem:HfiniteDim}
  For the minimizer $(w^*, b^*)$ of \eqref{SVM}
  we have $w^* \in \hatH \dfn F\tp[\R^m]$
  by \cref{lem:opt_parameters,lem:opt_parameters_SV}.
  Note that $\hatH$ is a finite-dimensional closed linear subspace of $H$,
  and thus a Hilbert space in its own right
  with the inner product of $H$ restricted to $\hatH$.
  Of course, $\dim \hatH = m - \dim \ker F\tp$
  by the dimension theorem.
  Based on the observations above, we can focus on the case
  in which $H$ is of finite dimension by identifying it with $\hatH$.
  This simplifies our upcoming analysis
  of data reduction in support vector machines.
\end{remark}

\section{Data Reduction Approach for Support Vector Machines}
\label{sec:VODRAandMODRA}

\subsection{Reformulation of the SVM problem}

Consider the polytopes $P^+ \dfn \conv(X^+)$ and $P^- \dfn \conv(X^-)$
generated in the real \emph{finite-dimensional} Hilbert space $H$ by the
two nonempty finite sets $X^+, X^- \subset H$ from \cref{sec:SVMs}.
For any pair $(w, b) \in H \x \R$ and any relation
${\sim} \in \set{<, \le, =, \ge, >}$, define
\begin{equation*}
  H^\sim(w, b) \dfn \defset{h \in H}{\prodH{w}{h} \sim b}.
\end{equation*}

\begin{remark}
  It is well-known (by linear separation of bounded polyhedral convex sets
  in Hilbert spaces) that the following statements are equivalent:
  \begin{itemize}
  \item $P^+ \cap P^- = \0$.
  \item $\exists\, (w, b) \in H \x \R\:
    H^>(w, b) \supset P^+$ and $H^<(w, b) \supset P^-$.
  \item $\exists\, (w, b) \in H \x \R\:
    H^>(w, b) \supset X^+$ and $H^<(w, b) \supset X^-$.
  \item $\exists\, (w, b) \in H \x \R\:
    H^\ge(w, b+1) \supset P^+$ and $H^\le(w, b-1) \supset P^-$.
  \item $\exists\, (w, b) \in H \x \R\:
    H^\ge(w, b+1) \supset X^+$ and $H^\le(w, b-1) \supset X^-$.
  \end{itemize}
  By Minkowski's theorem, we have $P^\pm = \conv(\ext P^\pm)$,
  where $\ext P^\pm$ is the set of extreme points (vertices)
  of the polyhedron $P^\pm$.
  Thus, one could also work with $\ext P^\pm$ instead of $X^\pm$.
\end{remark}

\begin{definition}
  For $\mu \in \set{0, 1}$, define the \emph{feasible separating area}
  (if $\mu = 1$, \emph{feasible strict separating area})
  \begin{equation*}
    \Hpm\mu \dfn \bigcup_{(w,b) \in \Hz \x \R} \,
    \defset{x \in H^=(w, b)}{H^\ge(w, b+\mu) \supset X^+
      \text{ and } H^\le(w, b-\mu) \supset X^-},
  \end{equation*}
  as well as the \emph{set of separating normals}
  (if $\mu = 1$, \emph{strict separating normals}) by
  \begin{equation*}
    \Wpm\mu \dfn
    \defset{w \in H}{\exists\, b \in \R:
      H^\ge(w, b+\mu) \supset X^+ \text{ and } H^\le(w, b-\mu) \supset X^-}.
  \end{equation*}
\end{definition}
It is easy to check that the following assertions are equivalent:
\begin{itemize}
\item \eqref{SVM} has a solution ($w^*, b^*$).
\item $S \ne \0$, i.e.,
  $\exists\,(w,b) \in H \x \R\: F w - b y - e \in \Rmp$.
\item $\Wpm1 \ne \0$.
\item $\Hpm1 \ne \0$.
\item $P^+ \cap P^- = \0$.
\end{itemize}

\begin{figure}
  \centering
  \scalebox{0.64}{\input{fig_2.TpX}}
  \caption{The set $\Hpm0$.}
\end{figure}

\begin{figure}
  \centering
  \scalebox{0.64}{\input{fig_3.TpX}}
  \caption{The convex cones $\Wpm0$ and $-\Wpm0^*$.}
\end{figure}

\begin{lemma}
  \label{lem:propertiesW0and1}
  Define $\Kpm \dfn \cone(X^+ - X^-)$. The following assertions are valid:
  \begin{enumerate}
  \item The sets $\Wpm0$ and $\Wpm1$ are convex with $\Wpm1 \subset \Wpm0$.
  \item $\Wpm1$ is coradiant,
    i.e, $t \cdot \Wpm1 \subseteq \Wpm1$ for all $t \ge 1$, but not a cone.
  \item $\Wpm0 = \Kpm^*$ and $\Wpm0^* = \Kpm$.
    Thus, $\Wpm0$ is a finitely constrained cone,
    while $\Wpm0^*$ is a finitely generated cone.
  \item If $\Wpm1 \ne \0$, then
    $\tcl \cone(\Wpm1) = \Wpm0$ and $\Wpm1^* = \Wpm0^*$.
  \end{enumerate}
\end{lemma}

\begin{proof}
  $ $
  \begin{enumerate}
  \item Convexity of $\Wpm0$ and $\Wpm1$ is easily checked,
    and $\Wpm1 \subset \Wpm0$ is obvious.
  \item Since $0_H \notin \Wpm1$
    we know that $\Wpm1$ is not a cone.
    For any $w \in H$, the following statements are equivalent:
    \begin{itemize}
    \item $w \in \Wpm1$,
    \item $\exists\, b \in \R$:
      $H^\ge(w, b + 1) \supset X^+$ and $H^\le(w, b - 1) \supset X^-$,
    \item $\exists\, b \in \R$: $\prodH{w}{x^+} > b > \prodH{w}{x^-}$
      for all $x^+ \in X^+$ and $x^- \in X^-$.
    \item $\prodH{w}{x^+} > \prodH{w}{x^-}$
      for all $x^+ \in X^+$ and $x^- \in X^-$,
    \item $\prodH{w}{x^+ - x^-} > 0$ for all $x^+ \in X^+$ and $x^- \in X^-$,
    \item $\exists \varepsilon > 0\: \prodH{w}{x^+ - x^-} \ge \varepsilon$
      for all $x^+ \in X^+$ and $x^- \in X^-$,
    \item $\exists \varepsilon > 0\: \prodH{w}{z} \ge \varepsilon$
      for all $z \in \R_{\ge 1} \cdot \conv(X^+ - X^-)$.
    \end{itemize}
    From this we observe that $\Wpm1$ is coradiant.
  \item For any $w \in H$, the following statements are equivalent:
    \begin{itemize}
    \item $w \in \Wpm0$,
    \item $\exists\, b \in \R$: $\prodH{w}{x^+} \ge b \ge \prodH{w}{x^-}$
      for all $x^+ \in X^+$ and $x^- \in X^-$,
    \item $\prodH{w}{x^+} \ge \prodH{w}{x^-}$
      for all $x^+ \in X^+$ and $x^- \in X^-$,
    \item $\prodH{w}{x^+ - x^-} \ge 0$ for all $x^+ \in X^+$ and $x^- \in X^-$,
    \item $\prodH{w}{k} \ge 0$ for all $k \in \Kpm$,
    \item $w \in \Kpm^*$.
    \end{itemize}
    Thus, $\Wpm0 = \Kpm^*$, and further
    $\Wpm0^* = \Kpm^{**} = \tcl \Kpm = \Kpm$ by the bipolar theorem.
    Of course,  $\Kpm = \cone(X^+ - X^-)$ is a finitely generated cone
    (since $X^+ - X^-$ is nonempty and finite),
    hence $\Kpm^* = \Wpm0$ is a finitely constrained cone.
  \item
    From $\Wpm1 \subset \Wpm0$ we obtain $\tcl \cone(\Wpm1) \subseteq \Wpm0$
    since $\Wpm0$ is a closed convex cone.

    Take some $w \in \Wpm0$ and $w' \in \Wpm1$.
    Then, $w(t) \dfn w + t \cdot w' \in \cone(\Wpm1)$ for all $t > 0$.
    Indeed, for any $t > 0$, based on the pair ($w(t), b$) with a
    suitable $b \in \R$ one has a strict separation of $X^+$ and $X^-$.
    Then, it is easy to check that there is $s > 0$
    such that $s \cdot w(t) \in \Wpm1$, hence
    $w(t) \in \frac1s \cdot \Wpm1 \subset \cone(\Wpm1)$.
    Since $w(t) = w + t \cdot w' \to w$ for $t \to 0$,
    we conclude that $w \in \tcl \cone(\Wpm1)$.

    From $\tcl \cone(\Wpm1) = \Wpm0$ we finally infer
    $\Wpm0^* = (\tcl \cone(\Wpm1))^* = \Wpm1^*$.
    \qedhere
  \end{enumerate}
\end{proof}

\begin{lemma}
  \label{lem:propertiesW0and1-deduplicate}
  The following assertions are valid:
  \begin{enumerate}
  \item Given a nonempty subset $W \subseteq H$,
    a pair $(w, b) \in W \x \R$ and $\mu \in \set{0,1}$, it holds
    \begin{align*}
      H^\ge(w, b + \mu) \supset X^+ &\iff
      H^\ge(w, b + \mu) \supseteq P^+ + W^*, \\
      H^\le(w, b - \mu) \supset X^- &\iff
      H^\le(w, b - \mu) \supseteq P^- - W^*.
    \end{align*}
  \item For $\mu \in \set{0,1}$,
    \begin{align*}
      \Wpm\mu = \defset{w \in H}{\exists\, b \in \R\:
      &H^\ge(w, b + \mu) \supseteq P^+ + \Wpm\mu^* \\ \text{and }
      &H^\le(w, b - \mu) \supseteq P^- - \Wpm\mu^*}.
    \end{align*}
  \item If $P^+ \cap P^- = \0$, then
    $\Hpm1 = H \setminus ((P^+ + \Wpm0^*) \cup (P^- - \Wpm0^*))$.
  \end{enumerate}
\end{lemma}

\begin{proof}
  $ $
  \begin{enumerate}
  \item The equivalences are obvious since
    $\prodH{\pm w}{w^*} \ge 0$ for $w \in W$ and $w^* \in \pm W^*$.
  \item This result follows immediately from (1)
    applied to $W \dfn \Wpm\mu$.
  \item If $P^+ \cap P^- = \0$, then the following assertions are equivalent:
    \begin{enumerate}[({A}1)]
    \item $x \in \Hpm1$.
    \item There are $w \in \Hz$, $b \in \R$ such that $x \in H^=(w, b)$,
      and $H^\ge(w, b + 1) \supset P^+$,
      as well as $H^\le(w, b - 1) \supset P^-$.
    \item There are $w \in \Hz$, $b \in \R$ such that $x \in H^=(w, b)$,
      and $H^>(w, b) \supset P^+$, as well as $H^<(w, b) \supset P^-$.
    \item There is $w \in \Hz$ such that
      $\prodH{w}{v} > 0$ for all $v \in V \dfn (P^+ - x) \cup (x - P^-)$.
    \item $0_H \notin \conv(V)$.
    \item $x \notin (P^+ + \Wpm0^*) \cup (P^- - \Wpm0^*)$.
    \end{enumerate}
    Indeed, the equivalences (A1) \tiff (A2) \tiff (A3) \tiff (A4)
    are easy to check.
    By linear separation of closed convex sets, we further have (A4) \tiff (A5).
    It remains to prove that (A5) \tiff (A6).
    Observe that $\Kpm = \Wpm0^*$ by \cref{lem:propertiesW0and1}(3).
    Suppose that $0_H \in \conv(V)$.
    Then, there are convex combinations
    $a = \sum_{i = 1}^k \alpha_i a_i \in P^+$ with $a_i \in P^+$,
    $b = \sum_{j = 1}^l \beta_j b_j \in P^-$ with $b_j \in P^-$, and
    $\lambda_1, \lambda_2 \in \R_+$ with $\lambda_1 + \lambda_2 = 1$ such that
    \begin{equation}
      \label{eq:0HinConvV}
      0_H = \lambda_1 (a - x) + \lambda_2 (x - b).
    \end{equation}
    Now, we consider three cases.

    \textit{Case 1.} For $\lambda_1 > \lambda_2$,
    condition \eqref{eq:0HinConvV} is equivalent to
    \begin{align*}
      x
      = \frac1{\lambda_1 - \lambda_2} (\lambda_1 a -  \lambda_2 b)
      = a + \frac{\lambda_2}{\lambda_1 - \lambda_2} (a - b)
      \in P^+ + \Kpm.
   \end{align*}
   Here we use the fact that
   $\Kpm = \cone(X^+ - X^-) = \cone(\conv(X^+ - X^-)) = \cone(P^+ - P^-)$.

   \textit{Case 2.} For $\lambda_1 < \lambda_2$,
   condition \eqref{eq:0HinConvV} is similarly equivalent to
   \begin{align*}
     x
     = \frac1{\lambda_1 - \lambda_2} (\lambda_1 a - \lambda_2 b)
     = b - \frac{\lambda_1}{\lambda_2 - \lambda_1} (a - b)
     \in P^- - \Kpm.
   \end{align*}
   \textit{Case 3.} The case $\lambda_1 = \lambda_2$ cannot occur:
   condition \eqref{eq:0HinConvV} then gives $a = b$,
   which contradicts our assumption $P^+ \cap P^- = \0$.

   From the three cases, we infer $x \in (P^+ + \Kpm) \cup (P^- - \Kpm)$.
   Conversely, suppose that $x \in (P^+ + \Kpm) \cup (P^- - \Kpm)$.
   Now consider two cases:

   \textit{Case 1.} Suppose that $x \in P^- - \Kpm$.
   Then, there are $t \ge 0$, $a \in X^+$, $b \in X^-$,
   and a convex combination $\_b = \sum_{j = 1}^l \beta_j b_j \in P^-$ such that
   \begin{equation*}
     x = \_b - t (a - b).
   \end{equation*}
   From this we get
   \begin{equation*}
     0_H
     = x + t a - (t b + \_b)
     = t (a - x) + ((t + 1) x - (t b + \_b)),
   \end{equation*}
   or equivalently,
   \begin{equation*}
     0_H = \frac{t}{t + 1} (a - x) + \Bigl( x - \frac1{t + 1} (t b + \_b) \Bigr).
   \end{equation*}
   Observing that $s := \frac{t}{t + 1} + 1 = \frac{2 t + 1}{t + 1} > 0$
   and $\lambda := \frac{t}{2 t + 1} \in [0, \frac12)$, we conclude that
   \begin{align*}
     0_H
     &= \frac{t}{s (t + 1)} (a - x) +
       \frac1s \Bigl( x - \frac1{t + 1} (t b + \_b) \Bigr) \\
     &= \lambda (a - x) +
       (1 - \lambda) \Bigl( x - \frac1{t + 1} (t b + \_b) \Bigr) \\
     & \in \conv\Bigl\{a - x, \,
       x - \frac{t}{t + 1} b - \frac1{t + 1} \_b \Bigr\} \\
     &\subseteq \conv((X^+ - x) \cup (x - \fgconv{b, b_1, \dots, b_l})) \\
     &\subseteq \conv((P^+ - x) \cup (x - P^-)).
   \end{align*}

   \textit{Case 2.} Suppose that $x \in P^+ + \Kpm$.
   The proof is analogous to Case 1.

   We conclude that $0_H \in \conv(V)$.
   \qedhere
  \end{enumerate}
\end{proof}

\begin{remark}
  Similar statements as in \cref{lem:propertiesW0and1}(3)
  are discussed in the article \cite{soltan2021separating}.
\end{remark}

\begin{figure}
  \centering
  \scalebox{0.55}{\input{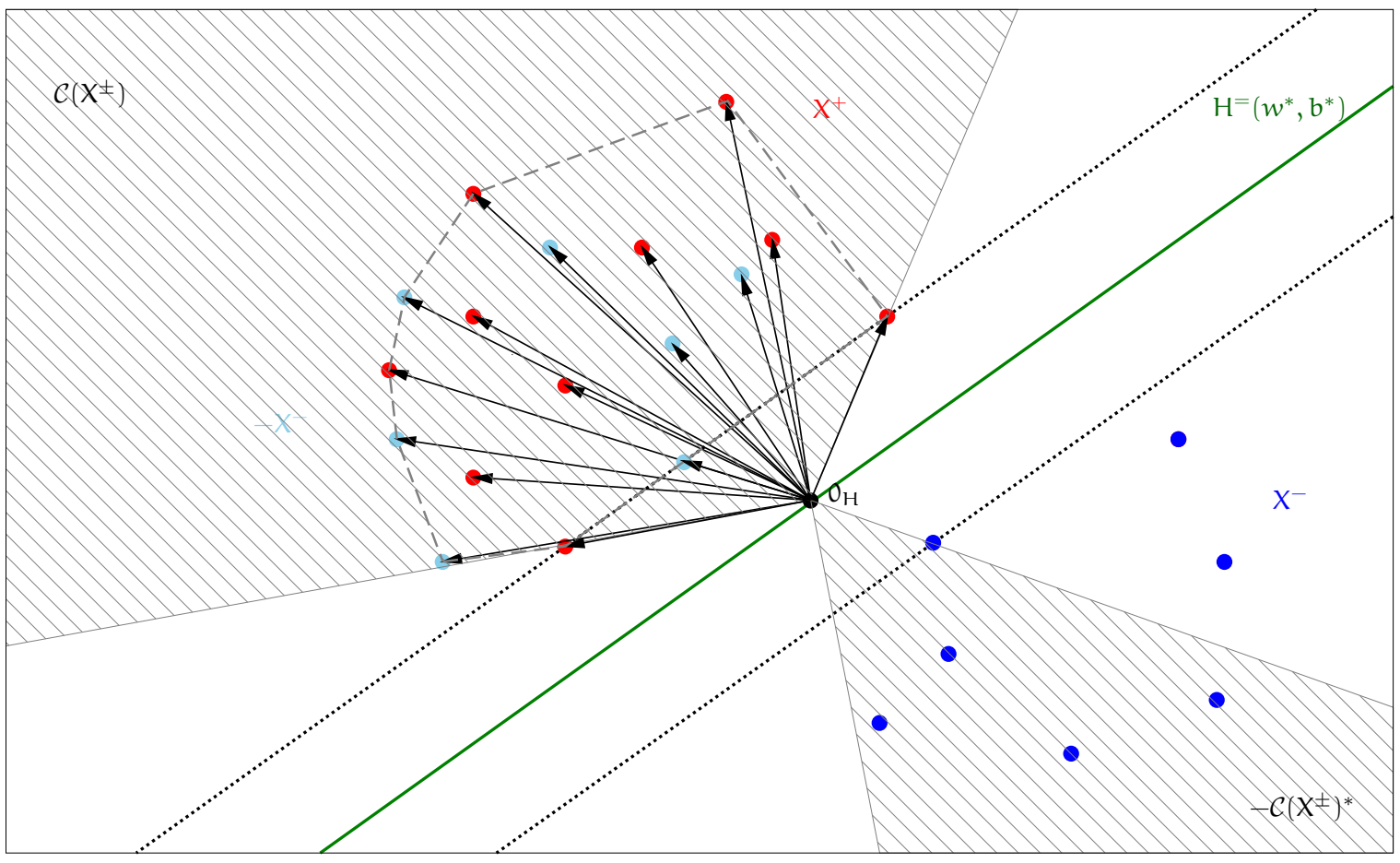}}
  \caption{The finitely generated cone $C = F\tp[\Rmp]$
    and the finitely constrained cone $-C^*$.}
  \label{fig:SVM-2a}
\end{figure}

In the sequel, the finitely generated cone
$C \dfn F\tp[\Rmp]$ in the Hilbert space $H$
and its finitely constrained dual cone $C^*$ in $H$ will be of interest,
see \cref{fig:SVM-2a}.
We will use the notation $\SD \dfn \set{\sd_i}_{i \in \Im} = X^+ \cup (-X^-)$.

\begin{lemma}
  \label{lem:propertiesConeC}
  Assume that $\0 \ne \SD \ne \set{0_H}$
  (e.g., if $X^+ \ne \0 \ne X^-$ and $X^+ \cap X^- = \0$).
  Recall the map $F \in L(H, \R^m)$ given as
  $F w = (\prodH{\sd_i}{w})_{i \in \Im}$
  with $F\tp \in L(\R^m, H)$ given as
  $F\tp \alpha = \sum_{i \in \Im} \alpha_i \sd_i$.
  Consider the convex cone $C \dfn F\tp[\Rmp]$ and its dual cone $C^*$.
  Then, the following assertions are valid:
  \begin{enumerate}
  \item $C = \fgcone{\sd_1, \dots, \sd_m} = \cone(\SD)$, i.e.,
    $C$ is a finitely generated cone.
  \item $C^* = \Inv F[\Rmp]$, i.e., $C^*$ is a finitely constrained cone.
  \item $C$ and $C^*$ are (closed convex) polyhedral cones.
  \item $C \ne H$ \tiff $C$ is nontrivial \tiff $C^*$ is nontrivial
    \tiff $C^* \ne \set{0_H}$ \tiff $0_H \notin \tint \conv(\SD)$.
  \item $C^*$ is solid with $0_H \notin X$
    \tiff $C$ is pointed with $0_H \notin X$
    \tiff $\Cz = F\tp[\Rmpz]$
    \tiff $0_H \notin \conv(\SD)$.
  \item If $0_H \notin X$, then $\tint C^* = \defset{u \in H}
    {\forall i \in \Im\: \prodH{\sd_i}{u} > 0} = \Inv F[\tint\Rmp]$,
    and so, $C^*$ is solid~\tiff $\Inv F[\tint\Rmp] \ne \0$.
  \item If $0_H \in \Hpm0$, then $C$ and $C^*$ are nontrivial.
  \item If $0_H \in \Hpm1$, then $C$ is nontrivial and pointed,
    while $C^*$ is nontrivial and solid.
  \end{enumerate}
\end{lemma}

\begin{proof}
  $ $
  \begin{enumerate}
  \item This is immediate from the defnitions.
  \item Noting that $\Rmp$ is a self-dual cone, we have
    \begin{align*}
      C^*
      &= \defset{u \in H}{\forall v \in F\tp[\Rmp]: \prodH{v}{u} \ge 0} \\
      &= \defset{u \in H}{\forall s \in \Rmp\: \prodH{F\tp s}{u} \ge 0} \\
      &= \defset{u \in H}{\forall s \in \Rmp\: \prodm{s}{F u} \ge 0} \\
      &= \defset{u \in H}{F u \in \Rmp} \\
      &= \Inv{F}[\Rmp].
    \end{align*}
    This shows that $C^*$ is a finitely constrained (polyhedral) cone.
  \item This follows immediately from (1) and (2).
  \item The equivalence ($C$ is nontrivial \tiff $C^*$ is nontrivial)
    for any closed convex cone is well-known.
    It is easy to check that $C \ne \set{0_H}$ \tiff $F\tp \not\equiv 0_H$,
    which holds due to $\SD \ne \set{0_H}$.
    Moreover, in a similar way as in \cite[Prop.\ 4.6(3)]{Guenther18} we have
    \begin{align*}
      0_H \in \tint \conv(\SD)
      &\iff 0_H \in \tint \fgconv{F\tp e_1, \dots, F\tp e_m} \\
      &\iff \fgcone{F\tp e_1, \dots, F\tp e_m} = H \\
      &\iff F\tp[\fgcone{e_1, \dots, e_m}] = H \\
      &\iff F\tp[\Rmp] = H \\
      &\iff C = H.
    \end{align*}
  \item In a finite-dimensional real normed space,
    it is well-known that for any nontrivial closed convex cone $C$ we have:
    $C$ is pointed \tiff $\tint C^* \ne \0$
    (see \cite[Sec.\ 1.1, Prop.\ 2.2.32]{GoeRiaTamZal2023}).
    For the case $\set{0_H} \ne C = H$, the latter equivalence is obvious.
    One can check (see also \cite[Prop.\ 4.6(4)]{Guenther18}) that
    \begin{align*}
      0_H \notin \conv(\SD)
      &\iff 0_H \notin \fgconv{F\tp e_1, \dots, F\tp e_m} \\
      &\iff 0_H \notin F\tp[\fgconv{e_1, \dots, e_m}] \\
      &\iff \fgconv{e_1, \dots, e_m} \cap \ker F\tp = \0 \\
      &\iff \Rmp \cap \ker F\tp = \set{0} \\
      &\iff \Cz = F\tp[\Rmpz] \\
      &\iff C \text{ is pointed and } 0_H \notin X.
    \end{align*}
    Note that $0_H \notin X$ means exactly that
    $F\tp e_i = \sd_i = y_i x_i \ne 0_H$ for all $i \in \Im$.
  \item First, note that the two identities
    $\tint\Rmp = \defset{u \in \R^m}{\forall s \in \Rmpz\: \prodm{s}{u} > 0}$
    and $\tint C^* = \defset{u \in H}{\forall c \in \Cz \: \prodH{c}{u} > 0}$
    are well-known (see \cite[Thm.\ 2.1, Rem.\ 2.6]{GuenKhaTam23b}
    for the case that $C$ is nontrivial;
    the case $\set{0_H} \ne C = H$ is obvious).
    Suppose that $\tint C^* \ne \0$ and $0_H \notin X$.
    By assertion (5) we have $\Cz = F\tp[\Rmpz]$, hence
    \begin{align*}
      \tint C^*
      &= \defset{u \in H}{\forall c \in F\tp[\Rmpz]\: \prodH{c}{u} > 0} \\
      &= \defset{u \in H}{\forall i \in \Im\: \prodH{F\tp e_i}{u} > 0} \\
      &= \defset{u \in H}{\forall i \in \Im\: \prodm{e_i}{F u} > 0} \\
      &= \defset{u \in H}{\forall s \in \Rmpz\:
        \prodm{s}{F u} > 0} \\
      &= \defset{u \in H}{F u \in \tint \Rmp} \\
      &= \Inv{F}[\tint\Rmp].
    \end{align*}
    Clearly, this shows that $\tint C^* \ne \0$ and $0_H \notin X$
    imply $\Inv{F}[\tint\Rmp] \ne \0$.
    Since $C^* = \Inv F[\Rmp]$ by (2), we have
    $\Inv F[\tint\Rmp] \subseteq \tint C^*$ by continuity of $F$.
    Thus, if $\Inv{F}[\tint\Rmp] \ne \0$, then $\tint C^* \ne \0$.
  \item Of course, $\SD \ne \set{0_H}$ implies
    $\set{0_H} \ne \cone(\SD) = C$.
    Suppose that $0_H \in \Hpm0$.
    Then, there is $(w,b) \in \Hz \x \R$ such that
    $0_H \in H^=(w, b)$ and $H^\ge(w, b) \supset X^+$ as well as
    $H^\le(w, b) \supset X^-$. Clearly, $b = \prodH{w}{0_H} = 0$.
    Then, $H^\ge(w, 0) = H^\le(-w, 0) \supset -X^-$,
    hence $H^\ge(w, 0) \supset \SD$.
    Since $H^\ge(w, 0)$ is a convex cone, we infer that
    $C = \cone(\SD) \subseteq H^\ge(w, 0) \ne H$.
  \item Since $0_H \in \Hpm1 \subseteq \Hpm0$,
    by (7) we have $\set{0_H} \ne C \subsetneq H$.
    There is $(w, b) \in \Hz \x \R$ such that $0_H \in H^=(w, b)$
    and $H^\ge(w, b + 1) \supset X^+$ as well as $H^\le(w, b - 1) \supset X^-$.
    Of course, we have $b = \prodH{w}{0_H} = 0$.
    Then, $H^\ge(w, 1) = H^\le(-w, -1) \supset -X^-$,
    hence $\conv(\SD) \subseteq H^\ge(w, 1)$.
    We conclude that $0_H \notin \conv(\SD)$.
    Thus, the conclusion follows from (5).
    \qedhere
  \end{enumerate}
\end{proof}

For any pair of subsets $R^\pm \subseteq X^\pm$
with $\SR = \set{\sd_{i_s}}_{s \in \Im[r]}$,
consider now $\FR \in L(H, \R^r)$ defined as
$\FR w \dfn (\prodH{\sd_{i_s}}{w})_{s \in \Im[r]}$,
and further the finitely generated cone
$\C(R^\pm) \dfn \FR\tp[\Rrp] \subset H$.
Clearly, we recover $F = \F(X^\pm)$ and $C = \C(X^\pm)$
(see \cref{fig:SVM-2a}), and similar to $C = \cone(\SD)$
(\cref{lem:propertiesConeC}(1)), we have $\C(R^\pm) = \cone(\SR)$.
Besides the sets of (strictly) separating normals,
we are now also interested in the following subsets of separating normals:
\begin{align*}
  \WKKT(X^\pm)
  &\dfn \defset{w \in \Wpm1}{\exists\, \alpha \in \Rmp, b \in \R\:
    (w, b, \alpha) \text{ is a KKT point of } \eqref{SVM}}, \\
  \W_C(X^\pm) &\dfn \Wpm1 \cap \C(X^\pm), \\
  \WSV(X^\pm) &\dfn \Wpm1 \cap \C(\SVC^\pm),
\end{align*}
where for any $w \in \Wpm1$ we define the (finite) sets of support vectors
\begin{align*}
  \SV^\pm(w) &\dfn \defset{x_i}{i \in \A^\pm(w)},
  &\SVC^\pm &\dfn \bigcup_{w \in \W_C(X^\pm)} \SV^\pm(w).
\end{align*}
Later we will also use $\W(R^\pm, \mu)$, $\Hyp(R^\pm, \mu)$,
$\W_C(R^\pm) = \W(R^\pm, \mu) \cap \C(R^\pm)$ for several choices of $R^\pm$.

\begin{proposition}
  \label{prop:wandWsets}
  Suppose that ($w^*, b^*$) solves \eqref{SVM}. Then,
  \begin{align*}
    \set{w^*}
    &= \WKKT(X^\pm) \subseteq \Wpm1 \cap \C(\SV^\pm(w^*))
      \subseteq \WSV(X^\pm) \subseteq \W_C(X^\pm)
      \subseteq \Wpm1 \subseteq \Wpm0.
  \end{align*}
\end{proposition}

\begin{proof}
  Noting that $w^* \in \Wpm1$,
  we have $\set{w^*} = \WKKT(X^\pm)$ by \cref{lem:SVMhasUniqueSolution}
  and \cref{lem:opt_parameters} combined with \cref{rem:Duality_KKT_CQ}.
  Clearly, we have $\WKKT(X^\pm) \subseteq \Wpm1$.
  The inclusion $\WKKT(X^\pm) \subseteq \C(\SV^\pm(w^*))$
  follows from the KKT conditions in \cref{lem:opt_parameters}
  and \cref{lem:opt_parameters_SV}.
  Moreover, since $w^* \in \W_C(X^\pm)$ (by \cref{lem:opt_parameters}),
  we also get $\C(\SV^\pm(w^*)) \subseteq \C(\SVC^\pm)$.
  Thus, $\WKKT(X^\pm) \subseteq
  \Wpm1 \cap \C(\SV^\pm(w^*)) \subseteq \WSV(X^\pm)$.
  Since $\SVC^\pm \subseteq X^\pm$ we get $\C(\SVC^\pm) \subseteq \C(X^\pm)$,
  hence $\WSV(X^\pm) \subseteq \W_C(X^\pm)$.
  The remaining inclusions
  $\W_C(X^\pm) \subseteq \Wpm1 \subseteq \Wpm0$ are obvious.
\end{proof}

In the following analysis, it will be convenient to define,
for any nonempty set $W \subseteq \Wpm1$,
an \emph{SVM type problem} by
\begin{equation*}
  \label{SVM_W}
  \begin{OP}[SVM$_W$]
    &\minimize_{w \in W} && \frac12 \normH{w}^2.
  \end{OP}
\end{equation*}

\begin{lemma}
  \label{lem:widehatW}
  Suppose that $(w^*, b^*)$ solves \eqref{SVM}.
  For any set $W \subseteq \Wpm1$ with $w^* \in W$,
  the SVM type problem \eqref{SVM_W} and the original problem \eqref{SVM}
  are equivalent in the sense that:
  \begin{itemize}
  \item if $(w, b)$ is a minimizer of \eqref{SVM},
    then $w$ is a minimizer of \eqref{SVM_W},
  \item if $w$ is a minimizer of \eqref{SVM_W},
    then $(w, \prodH{x_j}{w} - y_j)$ for any $j \in \A(w)$
    is a minimizer of \eqref{SVM}.
  \end{itemize}
\end{lemma}

\begin{proof}
  Let us first show the equivalence of \eqref{SVM} with \SVMW.
  Of course, if $(w, b) \in S$ is a minimizer of \eqref{SVM},
  then $w \in \Wpm1$ is a minimizer of \SVMW.
  Conversely, assume that $w \in \Wpm1$ is a minimizer of \SVMW.
  Then we have $(w, b) \in S$ for some $b \in \R$.
  It is easy to check that $(w, b)$ has to be the minimizer of \eqref{SVM},
  i.e., $(w, b) = (w^*, b^*)$.
  Moreover, it is clear that $\A^\pm(w, b) \ne \0$,
  because otherwise the margin can be increased
  (respectively, $\normH{w}^2$ decreased).
  Similar to the ideas in the proof of \cref{lem:opt_parameters},
  we conclude that $b = \prodH{x_j}{w} - y_j$
  for any $j \in \A(w, b) = \A(w)$.

  Now, we show that \eqref{SVM_W} is equivalent to \SVMW,
  which means here that the solution sets coincide.
  As we know from above, the given $w^*$ uniquely solves \SVMW.
  Due to $w^* \in W$, the vector $w^*$ is feasible for \eqref{SVM_W}.
  Hence, $w^*$ solves \eqref{SVM_W},
  taking into account that $W \subseteq \Wpm1$.
  Take a minimizer $w$ of \eqref{SVM_W} and suppose that $w \ne w^*$.
  Then $\set{w, w^*} \subset W \subseteq \Wpm1$
  and we have $\normH{w} \le \normH{w^*}$,
  a contradiction to $w^*$ uniquely solving \SVMW.
\end{proof}

Having in view \cref{prop:wandWsets},
we conclude from \cref{lem:widehatW} that \eqref{SVM_W} with
\begin{equation*}
  W \in \Set{\WKKT(X^\pm), \WSV(X^\pm), \W_C(X^\pm), \Wpm1}
\end{equation*}
is equivalent to the original SVM problem \eqref{SVM}.

\subsection{Vector optimization problems for data reduction}

Consider again the finitely generated cone $C$
and its finitely constrained dual cone $C^*$
(see the properties in \cref{lem:propertiesConeC}).
For reduced datasets $R^\pm \subseteq X^\pm \without{0_H}$
that obey $\SR \ne \0$ (hence $\card\SR = r > 0$),
consider $\C(R^\pm) = \FR\tp[\Rrp]$ (as already defined).
Throughout this work, we assume that the choice of $R^\pm$ ensures
\begin{equation*}
  \C(R^\pm) = \C(X^\pm) = C.
\end{equation*}
The following two vector optimization problems will be of interest:
\begin{equation*}
  \label{VOP:+D}
  \begin{OP}[VOP$^+$]
    &\minimize[C^*] && x \\
    &\st && x \in X^+
  \end{OP}
\end{equation*}
and
\begin{equation*}
  \label{VOP:-D}
  \begin{OP}[VOP$^-$]
    &\minimize[{-}C^*] && x \\
    &\st && x \in X^-.
  \end{OP}
\end{equation*}
In addition, we introduce corresponding
multi-objective optimization problems:
\begin{equation*}
  \label{MOP:+barD}
  \begin{OP}[MOP$^+$]
    &\minimize[\Rrp] && \FR x \\
    &\st && x \in X^+
  \end{OP}
\end{equation*}
and
\begin{equation*}
  \label{MOP:-barD}
  \begin{OP}[MOP$^-$]
    &\minimize[{-}\Rrp] && \FR x \\
    &\st && x \in X^-.
  \end{OP}
\end{equation*}

\begin{remark}
  \label{rem:extreme_rays_in_our_problems}
  Note that all four problems are discrete (combinatorial)
  optimization problems with finite feasible set $X^+$ or $X^-$, respectively.
  From a theoretical point of view, the corresponding vector problems
  where the finite feasible sets $X^+$ and $X^-$ are replaced
  by the polyhedra $P^+$ and $P^-$
  (while maintaining the objective functions and ordering cones involved
  based on the finite data $X^\pm$) are also of interest.
  In this case, the problems are continuous linear vector optimization problems.

  Note further that under the assumption that $C$ is nontrivial and pointed,
  the sets $R^\pm$ can be chosen such that
  $\defset{\fgcone{\sd_i}}{\sd_i \in \SR}$
  is exactly the nonempty and finite set of extremal rays of $C$
  (see \cref{ex:ExtremalRays} for more details).
\end{remark}

We are interested in the following sets of weakly efficient solutions
of the discrete vector problems
\begin{align*}
  X^\pm\CWEff &\dfn \WEff(X^\pm \mid \idH, \pm C^*), &
  X^\pm\RWEff &\dfn \WEff(X^\pm \mid \FR, \pm \Rrp)
\end{align*}
as well as in the sets of solutions of the
linear scalarized variants of the vector problems
\begin{align*}
  X^\pm\CScal
  &\dfn \bigcup_{w \in \Cz} \argmin_{x \in X^\pm} \, \prodH{\pm w}{x}, \\
  X^\pm\RScal
  & \dfn \bigcup_{\beta \in \Rrpz}
    \argmin_{x \in X^\pm} \, \prodr{\pm\beta}{\FR x}.
\end{align*}
In the following result, we state first relationships
between the sets $\SVC^\pm$ and $X^\pm\CScal$.
\begin{lemma}
  \label{lem:SVandScal}
  Suppose that ($w^*, b^*$) solves \eqref{SVM}. Then,
  \begin{equation*}
    \SV^\pm(w^*) \subseteq \SVC^\pm =
    \bigcup_{w \in \Wpm1 \cap C} \SV^\pm(w) \subseteq
    \bigcup_{w \in \Cz} \SV^\pm(w) = X^\pm\CScal.
  \end{equation*}
\end{lemma}

\begin{proof}
  Of course, $w^* \in \Wpm1 \cap C$ by \cref{lem:opt_parameters},
  which immediately yields $\SV^\pm(w^*) \subseteq \SVC^\pm$.
  Since $\SV^\pm(w) = \argmin_{x \in X^\pm} \prodH{\pm w}{x}$ for any $w \in H$,
  we obtain $\bigcup_{w \in \Cz} \SV^\pm(w) = X^\pm\CScal$.
  Finally, $\Wpm1 \cap C \subseteq \Cz$ ensures that
  $\SVC^\pm \subseteq X^\pm\CScal$.
\end{proof}

\begin{remark}
  Note that the inclusion $\SV^\pm(w^*) \subseteq X^\pm\CScal$
  as provided by \cref{lem:SVandScal} can be strict,
  as our \cref{ex:SVM} (Cases 1 and 3) shows.
\end{remark}

Furthermore, we introduce the sets of weakly efficient solutions
of the continuous vector problems
\begin{align*}
  P^\pm\CWEff &\dfn \WEff(P^\pm \mid \idH, \pm C^*), &
  P^\pm\RWEff &\dfn \WEff(P^\pm \mid \FR, \pm \Rrp)
\end{align*}
as well as the sets of solutions of the
linear scalarized variants of the  vector problems
\begin{align*}
  P^\pm\CScal
  &\dfn \bigcup_{w \in \Cz} \argmin_{x \in P^\pm} \, \prodH{\pm w}{x}, \\
  P^\pm\RScal
  &\dfn \bigcup_{\beta \in \Rrpz} \argmin_{x \in P^\pm} \, \prodr{\pm\beta}{\FR x}.
\end{align*}

The next lemma will be useful to state in \cref{prop:Xpm_WEFF_Scal}
important relationships between the solutions
of the above scalar and vector problems.
From now on we denote the frequently used map $\FR$ by $F_R$.

\begin{lemma}
  \label{lem:WEffvsScal}
  Consider the convex cone $C = F_R\tp[\Rrp]$
  and its dual cone $C^* = \Inv{F_R}[\Rrp]$,
  a nonempty set $\Omega \subseteq H$ and a function $f\: H \to H$.
  Then, the following assertions are valid
  (with $\Scal(\dots)$ in items (2) and (3) defined and used only locally):
  \begin{enumerate}
  \item $\WEff(\Omega \mid f, \pm C^*) =
    \WEff(\Omega \mid F_R \circ f, \pm \Rrp)$.
  \item The set $\Scal(\Omega \mid f, \pm C) \dfn \bigcup_{w \in \Cz}
    \argmin_{x \in \Omega} \prodH{\pm w}{f(x)}$
    is a subset of $\WEff(\Omega \mid f, \pm C^*)$.
    Moreover, if $C$ is pointed and $f[\Omega] \pm C^*$ is a convex set
    (e.g., if $f$ is affine linear and $\Omega$ is convex), then
    $\Scal(\Omega \mid f, \pm C) = \WEff(\Omega \mid f, \pm C^*)$.
  \item The set $\Scal(\Omega \mid F_R \circ f, \pm \Rrp) \dfn
    \bigcup_{\beta \in \Rrpz}
    \argmin_{x \in \Omega} \prodr{\pm \beta}{(F_R \circ f)(x)}$
    is a subset of $\WEff(\Omega \mid (F_R \circ f), \pm \Rrp)$.
    Moreover, if $(F_R \circ f)[\Omega] \pm \Rrp$ is a convex set
    (e.g., if $f$ is affine linear and $\Omega$ is convex), then
    $\Scal(\Omega \mid F_R \circ f, \pm \Rrp) =
    \WEff(\Omega \mid (F_R \circ f), \pm \Rrp)$.
  \item It holds
    $\Scal(\Omega \mid f, \pm C) \subseteq
    \Scal(\Omega \mid F_R \circ f, \pm \Rrp)$.
    If further $C$ is pointed (or equivalently
    $0_H \notin \conv(\SR)$ by \cref{lem:propertiesConeC}(5)), then
    $\Scal(\Omega \mid f, \pm C) = \Scal(\Omega \mid F_R \circ f, \pm \Rrp)$.
  \end{enumerate}
\end{lemma}

\begin{proof}
  $ $
  First, note that $0_H \notin \SR \ne \0$,
  which ensures that $C = \C(R^\pm) \ne \set{0_H}$.
  \begin{enumerate}
  \item Suppose that $\tint C^* = \0$
    (or equivalently, $C$ is not pointed). Then,
    $\WEff(\Omega \mid f, \pm C^*) = \Omega \supseteq
    \WEff(\Omega \mid F_R \circ f, \pm \Rrp)$.
    If $ \Omega \setminus WEff(\Omega \mid F_R \circ f, \pm \Rrp) \ne \0$,
    then immediately $\Inv{F}[\tint\Rrp] \ne \0$.
    By \cref{lem:propertiesConeC}(5) (applied to $R^\pm$ instead of $X^\pm$)
    we infer $\tint C^* = \tint \C(R^\pm)^* \ne \0$: a contradiction.

    Now, assume that $\tint C^* \ne \0$ (or equivalently, $C$ is pointed).
    Applying \cref{lem:propertiesConeC}(6) to $R^\pm$ instead of $X^\pm$,
    we get $\tint C^* = \Inv{F_R}[\tint \Rrp]$.
    Thus, for any $x, y \in \Omega$, we have
    \begin{align*}
      f(x) \in f(y) \pm \tint C^*
      &\iff F_R(f(x) - f(y)) \in \pm \tint \Rrp  \\
      &\iff (F_R \circ f)(x) \in (F_R \circ f)(y) \pm \tint \Rrp.
    \end{align*}
    This shows that $\WEff(\Omega \mid f, \pm C^*) =
    \WEff(\Omega \mid F_R \circ f, \pm \Rrp)$.
  \item Take any $w \in \Cz$ and
    $\_x \in \argmin_{x \in \Omega} \prodH{\pm w}{f(x)}$.
    Assume that the first claim does not hold:
    $\_x \notin \WEff(\Omega \mid f, \pm C^*)$, i.e.,
    there is $x \in \Omega$ such that $f(\_x) - f(x) \in \pm \tint C$.
    Taking into account that $C^* \without{0_H} =
    \defset{z \in H}{\forall k \in \tint C\: \prodH{k}{z} > 0}$
    for the closed solid convex cone $C$,
    see, e.g., \cite{KhazayelEtAl2021},
    we conclude that $\prodH{f(\_x) - f(x)}{\pm w} > 0$ or,
    equivalently, $\prodH{\pm w}{f(\_x)} > \prodH{\pm w}{f(x)}$.
    This is a contradiction to the minimizing property of $\_x$.

    Suppose that $C$ is pointed.
    Note that $C = \tcl C = C^{**}$ by the bipolar theorem.
    By \cref{lem:propertiesConeC}(5) (applied to $R^\pm$ instead of $X^\pm$),
    $C^*$ is solid if and only if $C$ is pointed.
    Since $C \ne \set{0_H}$, the pointedness ensures that $C$ is nontrivial,
    which is equivalent to the fact that $C^*$ is nontrivial by
    \cref{lem:propertiesConeC}(4) (applied to $R^\pm$ instead of $X^\pm$).
    For the case that $C^*$ is a nontrivial solid cone
    and $f[\Omega] \pm C^*$ is a convex set, it is well-known that
    $\Scal(\Omega \mid f, \pm C) = \WEff(\Omega \mid f, \pm C^*)$,
    see, e.g., \cite[Prop.\ 5.1, Rem.\ 5.3]{Guenther2022}
    and the references therein.
  \item The initial subset relationship is proved as in (2).
    Since by assumption $(F_R \circ f)[\Omega] \pm \Rrp$ is a convex set,
    the classical linear scalarization method
    (weighted sum method in $\R^r$) ensures that
    $\Scal(\Omega \mid F_R \circ f, \pm \Rrp) =
    \WEff(\Omega \mid (F_R \circ f), \pm \Rrp)$.
  \item For any $w \in \Cz$ and $\beta \in \Rrpz$
    such that $w = F_R\tp \beta$, we have
    \begin{align*}
      \smash[b]{\argmin_{x \in \Omega}} \, \prodr{\pm \beta}{(F_R \circ f)(x)}
      &= \defset{\_x \in \Omega}{\nexists x \in \Omega\:
        \prodr{\pm \beta}{(F_R \circ f)(x)} <
        \prodr{\pm \beta}{(F_R \circ f)(\_x)}} \\
      &= \defset{\_x \in \Omega}{\nexists x \in \Omega\:
        \prodH{\pm F_R\tp \beta}{f(x)} < \prodH{\pm F_R\tp \beta}{f(\_x)}} \\
      &= \defset{\_x \in \Omega}{\nexists x \in \Omega\:
        \prodH{\pm w}{f(x)} < \prodH{\pm w}{f(\_x)}} \\
      &= \argmin_{x \in \Omega} \, \prodH{\pm w}{f(x)}.
    \end{align*}
    Since $C = F_R\tp[\Rrp]$, we easily obtain
    $\Cz \subseteq F_R\tp[\Rrpz]$ and hence
    $\Scal(\Omega \mid f, \pm C^*) \subseteq
    \Scal(\Omega \mid F_R \circ f, \pm \Rrp)$.
    If $C$ is pointed (and taking into account that $0_H \notin \SR$),
    we then have $\Cz = F_R\tp[\Rrpz]$ by \cref{lem:propertiesConeC}(5)
    (applied to $R^\pm$ instead of $X^\pm$), which ensures that
    $\Scal(\Omega \mid f, \pm C^*) =
    \Scal(\Omega \mid F_R \circ f, \pm \Rrp)$.
    \qedhere
  \end{enumerate}
\end{proof}

\begin{proposition}
  \label{prop:Xpm_WEFF_Scal}
  The following assertions are valid (each applying to both $X^+$ and $X^-$):
  \begin{enumerate}
  \item $X^\pm\CScal = X^\pm \cap P^\pm\CScal
    \subseteq \tbd P^\pm \cap X^\pm\CWEff$.
  \item $X^\pm\CScal \subseteq X^\pm\RScal \subseteq X^\pm\RWEff = X^\pm\CWEff$.
  \item $P^\pm\CScal \subseteq  P^\pm\RScal = P^\pm\RWEff = P^\pm\CWEff$.
  \item If $C$ is pointed
    (or equivalently $0_H \notin \conv(\SR)$
    by \cref{lem:propertiesConeC}(5)), then
    $P^\pm\RScal = P^\pm\CScal = P^\pm\CWEff$ and
    $X^\pm\RScal = X^\pm\CScal = X^\pm \cap P^\pm\CScal = X^\pm \cap P^\pm\CWEff$.
  \item If $C$ is not pointed, then
    $X^\pm\RWEff = X^\pm\CWEff = X^\pm$ and $P^\pm\RWEff = P^\pm\CWEff = P^\pm$.
  \end{enumerate}
\end{proposition}

\begin{proof}
  The proof of this proposition is based on \cref{lem:WEffvsScal}
  applied to $\Omega \in \{X^\pm, P^\pm\}$ and $f \equiv \idH$.
  \begin{enumerate}
  \item The inclusion $X^\pm\CScal \subseteq X^\pm\CWEff$
    follows from \cref{lem:WEffvsScal}(2).
    Since linear maps over polytopes (here $P^+$ or $P^-$)
    attain their minimum at an extreme point,
    we have $X^\pm \cap P^\pm\CScal = X^\pm\CScal$.
    To show that $X^\pm \cap P^\pm\CScal \subseteq \tbd P^\pm$,
    take some $w \in \C(X^\pm) \without{0_H}$.
    Assume that the claim is wrong: there is
    $\_x \in X^\pm \cap \tint P^\pm \cap \argmin_{x \in P^\pm} \prodH{\pm w}{x}$.
    Then, since $w \ne 0_H$ and $\_x \in \tint P^\pm$,
    there is $t > 0$ such that $\_x - t (\pm w) \in P^\pm$.
    Hence, $\prodH{\pm w}{\_x - t (\pm w)} =
    \prodH{\pm w}{\_x} - t \normH{w}^2  < \prodH{\pm w}{\_x}$:
    a contradiction.
  \item The inclusion $X^\pm\CScal \subseteq X^\pm\RScal$
    follows directly from (4),
    the inclusion $X^\pm\RScal \subseteq X^\pm\RWEff$
    follows from \cref{lem:WEffvsScal}(3),
    and the equality $X^\pm\RWEff = X^\pm\CWEff$
    follows from \cref{lem:WEffvsScal}(1).
  \item The inclusion $P^\pm\CScal \subseteq P^\pm\RScal$
    follows from \cref{lem:WEffvsScal}(4)
    and the equality $P^\pm\RWEff = P^\pm\CWEff$
    follows from \cref{lem:WEffvsScal}(1).
    Finally, since $\idH$ is affine linear and $P^\pm$ is a convex set,
    the equality $P^\pm\RScal = P^\pm\RWEff$
    follows from \cref{lem:WEffvsScal}(3).
  \item Since $C$ is pointed, $\idH$ is affine linear and $P^\pm$ is a convex set,
    the linear scalarization result in \cref{lem:WEffvsScal}(2)
    gives $P^\pm\CScal = P^\pm\CWEff$. Thus, (1) yields
    $X^\pm\CScal = X^\pm \cap P^\pm\CScal= X^\pm \cap P^\pm\CWEff$.
    The equalities $P^\pm\RScal = P^\pm\CScal$ and $X^\pm\RScal = X^\pm\CScal$
    follow directly from \cref{lem:WEffvsScal}(4) by the pointedness of $C$.
  \item Suppose that $C$ is not pointed. By \cref{lem:propertiesConeC}(5)
    (applied for the set $R^\pm$ instead of $X^\pm$)
    we infer $\tint C^* = \tint \C(R^\pm)^* = \0$,
    and so $X^\pm = X^\pm\CWEff = X^\pm\RWEff$
    and $P^\pm = P^\pm\CWEff = P^\pm\RWEff$
    taking into account assertions (2) and (3).
    \qedhere
  \end{enumerate}
\end{proof}

\begin{example}
  Note that $X^\pm\CScal = X^\pm \cap  P^\pm\CWEff
  \subsetneq (\tbd P^\pm)\cap X^\pm\CWEff$ may occur
  (even under the assumption that $C$ is pointed).
  Consider the datasets $X^+ \dfn \set{(0,2), (2,0), (1.5, 1.5)}$
  and $X^- \dfn \set{(-1.5, -1.5)}$.
  Put $R^+ \dfn \set{(0,2), (2,0)}$ and $R^- \dfn \0$.
  It is easy to check that
  $\C(R^\pm) = \C(X^\pm) = \R^2_+ = \C(X^\pm)^* = \C(R^\pm)^*$ and
  $X^\pm\CScal = X^+ \cap P^+\CWEff = R^+
  \subsetneq X^+ = (\tbd P^+)\cap X^+\CWEff$.
\end{example}

\begin{remark}
  \label{rem:transformation}
  Our results stated in \cref{lem:WEffvsScal} are similar
  to known transformation results in vector optimization;
  see, e.g., \cite[Thm.\ 3.1]{DempeEtAl2015},
  \cite[Thm.\ 3.1, Thm.\ 3.3]{LoehneZillmann2025}.
  Note that some transformation techniques for linear vector optimization
  (see, e.g., \cite{LoehneWeissing2016, LoehneWeissing2017})
  require that a half-space representation of the polyhedron
  which determines the feasible set $\Omega$ ($P^+$ or $P^-$ in our case)
  is available or is computed beforehand.
  At least in a low-dimensional space $H = \R^n$
  this is an option in the SVM context.
\end{remark}

\begin{remark}
  \label{rem:Benson}
  \Cref{prop:Xpm_WEFF_Scal} provides also sufficient conditions for
  $X^\pm_{\diamond\textup{-Scal}} = X^\pm \cap P^\pm\dWEff$
  with $\diamond \in \set{\Rrp, C}$.
  Note that in the case $H = \R^n$
  one can use tools from linear vector optimization to compute $P^\pm\dWEff$
  (e.g., Benson-type algorithms
  \cite{Benson1998,ehrgott2012dual,LoehneWeissing2016,LoehneWeissing2017}
  or multi-objective simplex algorithms, see
  \cite[Ch.~7]{ehrgott2005multicriteria},
  \cite[Ch.~7]{dinhtheluc2016multiobjective}, \cite{rudloff2017parametric}).
  However, for large datasets ($n$ and $r$ large),
  there are limitations to computing these sets.
  Of course, choosing suitable reduced sets $R^\pm$
  is the key to obtain $r \ll m$,
  as highlighted in \cref{rem:extreme_rays_in_our_problems}.
  It should be noted that there are further reduction techniques
  in linear vector optimization
  (see, e.g., \cite{LoehneZillmann2025}, \cite{DempeEtAl2015})
  that aim at reducing the number of linear objectives
  (here the numbers $n$ and $r$).
  In our SVM data reduction approaches, we use the efficient methods
  presented in \cref{sec:prelimaries} for computing $X^\pm\dWEff$
  for discrete vector optimization problems with finite feasible sets.
  In this case, large datasets are more tractable.
  One disadvantage from the perspective of data reduction
  is that we aim at computing $X^\pm\dWEff$,
  which is a superset of $X^\pm \cap P^\pm\dWEff$.
  However, restricting to $(\tbd X^\pm) \cap X^\pm\dWEff$
  may help if a member test for $\tbd X^\pm$ is available
  (e.g., an LP approach with worst-case complexity $O(m^2)$
  for fixed dimension $n$).
  Note that, if one has a half-space representation of $P^\pm \subseteq H = \R^n$,
  i.e., $P^\pm = \defset{x \in H}{A^\pm x \le b^\pm}$
  with $A^\pm \in \R^{k_{\pm} \x n}$ and $b^\pm \in \R^{k_{\pm}}$,
  then $X^\pm\dWEff \cap \tbd P^\pm =
  \defset{x \in X^\pm\dWEff}{\exists i \in [k_{\pm}]\: (A^\pm x)_i = b^\pm_i}$.
\end{remark}

\subsection{Multi-Objective Optimization Data Reduction Approach for SVMs}
\label{sec:data_reduction}

Here we start by presenting an important auxiliary result
(the proof of which is based on \cref{lem:widehatW})
that will be key to proving our main data reduction result
in \cref{th:WEFF_CX+X-}.

\begin{lemma}
  \label{lem:Omega}
  Consider nonempty sets $\Omega^+ \subseteq X^+$ and $\Omega^- \subseteq X^-$.
  Suppose that $(w^*, b^*)$ solves \eqref{SVM}
  based on the datasets $X^+$ and $X^-$, and moreover
  \begin{equation*}
    \set{w^*} \subset \W_C(\Omega^\pm) =
    \W(\Omega^\pm, 1) \cap \C(\Omega^\pm) \subseteq \Wpm1.
  \end{equation*}
  Then, the following SVM type problems are equivalent:
  \begin{enumerate}[(P1)]
  \item \eqref{SVM} based on the datasets $X^+$ and $X^-$,
  \item \SVMW,
  \item \SVMP{\W_C(\Omega^\pm)},
  \item \SVMP{\W(\Omega^\pm, 1)},
  \item \eqref{SVM} based on the reduced datasets $\Omega^+$ and $\Omega^-$.
  \end{enumerate}
\end{lemma}

\begin{proof}
  Note that the equivalence between any two SVM type problems
  is understood in the sense that the minimizers coincide,
  while the equivalence between an SVM type problem and the original SVM problem
  is understood in the sense of \cref{lem:widehatW}.
  The equivalences (P1) \tiff (P2) \tiff (P3) are due to \cref{lem:widehatW}:
  for (P1) \tiff (P2) use $W \dfn \Wpm1$,
  for (P1) \tiff (P3) use $W \dfn \W_C(\Omega^\pm)$.
  In addition, the equivalences (P3) \tiff (P4) \tiff (P5)
  are due to \cref{lem:widehatW} applied to $\Omega^\pm$ in the role of $X^\pm$:
  for (P3) \tiff (P5) use $W \dfn \W_C(\Omega^\pm)$,
  for (P4) \tiff (P5) use $W \dfn \W(\Omega^\pm)$.
\end{proof}

Moreover, we need the following lemma,
which studies relationships between several
data-dependent notions used in our approach
(cone $C$, sets of separating normals $\W$, feasible separating areas $\Hyp$)
by enlarging (or shrinking) the datasets.

\begin{lemma}
  \label{lem:propertiesWandC}
  For $\mu \in \set{0,1}$ and any nonempty sets $\Omega^\pm \subseteq X^\pm$
  the following assertions are valid:
  \begin{enumerate}
  \item $\C(\Omega^\pm) \subseteq \C(X^\pm)$ and
    $\C(\Omega^\pm)^* \supseteq \C(X^\pm)^*$.
  \item $\C(\SVC^\pm) \subseteq \C(X^\pm\CScal)
    \subseteq \C(X^\pm\CWEff) \subseteq \C(X^\pm)$ and \\
    $\C(\SVC^\pm)^*  \supseteq \C(X^\pm\CScal)^*
    \supseteq \C(X^\pm\CWEff)^* \supseteq \C(X^\pm)^*$.
  \item $\Wpm\mu \subseteq \W(\Omega^\pm, \mu)$ and
    $\Hpm\mu \subseteq \Hyp(\Omega^\pm, \mu)$.
  \item $\Wpm\mu \subseteq \W(X^\pm\CWEff, \mu)
    \subseteq \W(X^\pm\CScal, \mu) \subseteq \W(\SVC^\pm, \mu)$ and \\
    $\Hpm\mu \subseteq \Hyp(X^\pm\CWEff, \mu)
    \subseteq \Hyp(X^\pm\CScal, \mu) \subseteq \Hyp(\SVC^\pm, \mu)$.
  \end{enumerate}
\end{lemma}

\begin{proof}
  $ $
  \begin{enumerate}
  \item Since $\Omega^\pm \subseteq X^\pm$, we have
    $\C(\Omega^\pm) = \cone(\Omega^+ \cup (-\Omega^-))
    \subseteq \cone(\SD) =  \C(X^\pm)$.
    It is well-known that this implies
    $\C(X^\pm)^* \subseteq \C(\Omega^\pm)^*$.
  \item Use (1) and the fact that
    $\SVC^\pm \subseteq X^\pm\CScal \subseteq X^\pm\CWEff \subseteq X^\pm$.
  \item Any (strict) separation for the larger datasets $X^\pm$ is a
    (strict) separation for the smaller datasets $\Omega^\pm \subseteq X^\pm$,
    hence $\Wpm\mu \subseteq \W(\Omega^\pm, \mu)$.
    Of course, this implies also
    $\Hpm\mu \subseteq \Hyp(\Omega^\pm, \mu)$.
  \item Use (3) and the fact that
    $\SVC^\pm \subseteq X^\pm\CScal \subseteq X^\pm\CWEff \subseteq X^\pm$.
    \qedhere
  \end{enumerate}
\end{proof}

The following two main data reduction theorems are key to justifying
the multi-objective data reduction approach.

\begin{theorem}[Main Data Reduction Theorem]
  \label{th:WEFF_CX+X-}
  Consider any datasets $\Omega^\pm \subseteq X^\pm$
  with $X^\pm\CScal \subseteq \Omega^\pm$.
  Then, the following assertions are valid:
  \begin{enumerate}
  \item The solution $w^*$ of \SVMW satisfies
    \begin{align*}
      \set{w^*} \subseteq \W(\Omega^\pm, 1) \cap \C(X^\pm\CScal)
      \subseteq \W(\Omega^\pm, 1) \cap \C(\Omega^\pm)
      \subseteq \W(X^\pm\CScal, 1) \cap \C(X^\pm)
      \subseteq \Wpm1.
    \end{align*}
  \item The following SVM type problems are equivalent:
    \begin{itemize}
    \item \eqref{SVM} based on the datasets $X^+$ and $X^-$,
    \item \SVMW,
    \item \SVMP{\W(\Omega^\pm, 1)},
    \item \eqref{SVM} based on the reduced datasets $\Omega^+$ and $\Omega^-$.
    \end{itemize}
  \end{enumerate}
\end{theorem}

\begin{proof}
  $ $
  \begin{enumerate}
  \item Taking into account that
    $\SVC^\pm \subseteq X^\pm\CScal \subseteq \Omega^\pm \subseteq X^\pm$,
    we have
    \begin{align*}
      \set{w^*}
      &\subset \W^\A_C(X^\pm) = \Wpm1 \cap \C(\SVC^\pm)
        \subseteq \W(\Omega^\pm, 1) \cap \C(\SVC^\pm)
        \subseteq \W(\Omega^\pm, 1) \cap \C(X^\pm\CScal) \\
      &\subseteq \W(\Omega^\pm, 1) \cap \C(\Omega^\pm)
        \subseteq \W(X^\pm\CScal, 1) \cap \C(X^\pm).
    \end{align*}
    It remains to prove that
    $\W(X^\pm\CScal, 1) \cap \C(X^\pm)  \subseteq \Wpm1$.
    To this end, consider any separating normal
    $w \in \W(X^\pm\CScal, 1) \cap C$.
    Then, we have
    \begin{equation*}
      H^\ge(w, b+1) \supseteq X^+\CScal \qtextq{and}
      H^\le(w, b-1) \supseteq X^-\CScal.
    \end{equation*}
    Take any $x \in X^+ \setminus X^+\CScal$ and note that
    $\0 \ne \argmin_{x \in X^\pm} \prodH{w}{x} \subseteq X^+\CScal$.
    Then, there is $\_x \in X^+\CScal$ such that $\prodH{w}{\_x} < \prodH{w}{x}$,
    or equivalently $\prodH{w}{x - \_x} > 0$. Thus,
    \begin{equation*}
      \prodH{w}{x} = \prodH{w}{\_x + (x - \_x)} =
      \prodH{w}{\_x} + \prodH{w}{x - \_x} \ge
      b+1 + \prodH{w}{x - \_x} > b + 1.
    \end{equation*}
    Analogous considerations are true for $x \in X^- \setminus X^-\CScal$.
    We conclude that
    \begin{equation*}
      H^\ge(w, b+1) \supset X^+ \qtextq{and}
      H^\le(w, b-1) \supset X^-,
    \end{equation*}
    hence $w \in \Wpm1$.
  \item By (1) we have $\set{w^*} \subset \W_C(\Omega^\pm) =
    \W(\Omega^\pm, 1) \cap \C(\Omega^\pm) \subseteq \Wpm1$,
    hence \cref{lem:Omega} yields the equivalence of the given problems.
    \qedhere
  \end{enumerate}
\end{proof}

Note that one can easily find simple examples where the inclusion
$\W(\SV^\pm(w^*)) \cap \C(\SV^\pm(w^*)) \subseteq \Wpm1$ is false.
The next main data reduction theorem provides an alternative
for the SVM problem based on reduced datasets $\Omega^\pm \subseteq X^\pm$
with $\SV^\pm(w^*) \subseteq \Omega^\pm$
(examples are given in \cref{lem:SVandScal}).

\begin{theorem}[Refined Data Reduction Theorem]
  \label{th:reduction_2}
  Suppose that $w^*$ solves \SVMW.
  Consider any datasets $\Omega^\pm \subseteq X^\pm$
  with $\SV^\pm(w^*) \subseteq \Omega^\pm$.
  Then, the following SVM type problems are equivalent:
  \begin{itemize}
  \item \eqref{SVM} based on the datasets $X^+$ and $X^-$,
  \item \SVMW,
  \item \SVMP{\W(\Omega^\pm, 1)},
  \item \eqref{SVM} based on the reduced datasets $\Omega^+$ and $\Omega^-$.
  \end{itemize}
\end{theorem}

\begin{proof}
  Due to \cref{lem:widehatW}, it suffices to show the equivalence
  of \SVMW and \SVMP{\W(\Omega^\pm, 1)}.

  First, we show that \SVMW and \SVMP{\W(\SV^\pm(w^*), 1)} are equivalent.

  Suppose that $w^*$ solves \SVMW.
  Then, there exist a dual vector $\alpha^* \in \R^m$ and $b^* \in \R$
  such that $(w^*, b^*, \alpha^*)$ satisfies the simplified KKT conditions
  of \cref{lem:opt_parameters_SV} for the datasets $X^\pm$.
  Taking into account that $\Wpm1 \subseteq \W(\SV^\pm(w^*), 1)$,
  we observe that there exists a dual vector
  $\beta^* \in \R^{\card{\A^\pm(w)}}$ such that
  $(w^*, b^*, \beta^*)$ satisfies the KKT conditions of \cref{lem:opt_parameters}
  for the reduced datasets $\SV^\pm(w^*)$.
  This means exactly that $w^*$ solves \SVMP{\W(\SV^\pm(w^*), 1)}.

  Now, assume that $w$ solves \SVMP{\W(\SV^\pm(w^*), 1)}.
  Since $w^*$ solves \SVMW,
  we have that $w^*$ solves \SVMP{\W(\SV^\pm(w^*), 1)}
  by the previous implication.
  This ensures $w = w^*$, hence $w \in\Wpm1$,
  which means that $w$ solves \SVMW.

  It remains to show that \SVMP{\W(\Omega^\pm, 1)}
  and \SVMP{\W(\SV^\pm(w^*), 1)} are equivalent.

  Taking into account that
  $w^* \in \Wpm1 \subseteq \W(\Omega^\pm, 1) \subseteq \W(\SV^\pm(w^*), 1)$,
  using \cref{lem:widehatW}
  (for the datasets $\SV^\pm(w^*)$ with $W = \W(\Omega^\pm, 1)$
  and for the datasets $\SV^\pm(w^*)$ with $W = \W(\SV^\pm(w^*), 1)$)
  we infer that \SVMP{\W(\SV^\pm(w^*), 1)} and \SVMP{\W(\Omega^\pm, 1)}
  are equivalent as well.
\end{proof}

\begin{remark}[VODRA and MODRA]
  Assume that $\Wpm1 \ne \0$, and that $C$ is nontrivial and pointed
  (e.g., if $0_H \in \Hpm1$ by \cref{lem:propertiesConeC}(8)).
  In our \emph{Vector Optimization Data Reduction Approach (VODRA)},
  for the sets $\Omega^\pm$ involved in \cref{th:reduction_2}
  (with $\SV^\pm(w^*) \subseteq \Omega^\pm \subseteq X^\pm$)
  we like to choose
  \begin{equation}
    \label{eq:Omega1}
    \Omega^\pm \in \Set{
      X^\pm\CWEff, (\tbd P^\pm) \cap X^\pm\CWEff, X^\pm \cap P^\pm\CWEff},
  \end{equation}
  while in our
  \emph{Multi-Objective Optimization Data Reduction Approach (MODRA)},
  we are interested in the choice
  \begin{equation}
    \label{eq:Omega2}
    \Omega^\pm \in
    \Set{X^\pm\RWEff, (\tbd P^\pm) \cap X^\pm\RWEff, X^\pm \cap P^\pm\RWEff}.
  \end{equation}
  The justification for these choices stems from
  \cref{lem:SVandScal,prop:Xpm_WEFF_Scal}.
  In view of \cref{th:reduction_2},
  the following SVM type problems are equivalent:
  \begin{itemize}
  \item \eqref{SVM} based on the datasets $X^+$ and $X^-$,
  \item \SVMW,
  \item \SVMP{\W(\Omega^\pm, 1)},
  \item \eqref{SVM} based on the reduced datasets $\Omega^+$ and $\Omega^-$.
  \end{itemize}
  Note that we also need to take into account the facts in \cref{rem:Benson}
  for the concrete choice of the reduced datasets $\Omega^\pm$.
\end{remark}

\subsection{SVM with data shift}
\label{sec:data_shifts}

Consider the original datasets $X^\pm$
(note that we can also directly work with some reduced datasets
such as $\Omega^\pm$ from \eqref{eq:Omega1} or \eqref{eq:Omega2})
and an arbitrary shift vector $h \in H$.
Suppose that the set of strict separating normals $\Wpm1$ is nonempty.
We consider the shifted datasets
\begin{equation*}
  X^\pm - h = \defset{x - h}{x \in  X^\pm}.
\end{equation*}
Then, the original SVM type problem
\begin{equation*}
  \label{SVM_W2}
  \begin{OP}[SVM$_{\Wpm1}$]
    &\minimize_{w \in \Wpm1} && \frac12 \normH{w}^2
  \end{OP}
\end{equation*}
is equivalent to the shifted SVM type problem
\begin{equation*}
  \label{SVM_W3}
  \begin{OP}[SVM$_{\Wpmh1}$]
    &\minimize_{w \in \W(X^\pm - h), 1)} && \frac12 \normH{w}^2.
  \end{OP}
\end{equation*}
Indeed, both feasible sets coincide,
\begin{align*}
  \Wpm1
  &= \defset{w \in H}{\exists\, b \in \R\:
    H^\ge(w, b+1) \supseteq X^+ \text{ and }
    H^\le(w, b-1) \supseteq X^-} \\
  &= \defset{w \in H }{\exists\, b \in \R\:
    H^\ge(w, b+1 - \prodH{w}{h}) \supseteq X^+ - h \\
  &\mkern128mu \text{ and }
    H^\le(w, b-1 - \prodH{w}{h}) \supseteq X^- - h} \\
  &= \defset{w \in H }{\exists\, b \in \R\:
    H^\ge(w, b+1) \supseteq X^+ - h \text{ and }
    H^\le(w, b-1) \supseteq X^- - h} \\
  &= \Wpmh1.
\end{align*}
Therefore, the minimizers of \eqref{SVM_W2} and \eqref{SVM_W3} coincide as well.
Denote the solution of \eqref{SVM_W3} by $w_h^* \in H$.
Moreover, put $b^*_h \dfn -y_j + \prodH{x_j - h}{w^*}$
for any $j \in \A^\pm(w^*)$.
Note that $\A^\pm(w^*)$ does not depend on a shift of the data.

In the following part of this section, we emphasize that the shift vector
considerably influences our data reduction approaches,
which are based on the cone $\C(X^\pm)$
and are described in \cref{sec:data_reduction}.
As we already know, we have $X^\pm\CScal \subseteq X^\pm\CWEff \subseteq X^\pm$,
hence $\card{X^\pm\CScal} \le \card{X^\pm\CWEff } \le \card{X^\pm}$.
\Cref{ex:SVM} emphasizes that the reduced datasets
$X^\pm\CScal$ ($= X^\pm \cap P^\pm\CWEff$ if $C$ is nontrivial and pointed)
and $X^\pm\CWEff$, respectively their cardinalities,
depend on the shift vector $h$.
In particular, in certain situations, we have $X^\pm\CWEff = X^\pm$,
which would not result in any data reduction.
This shows that the shift-dependent cone
\begin{equation*}
  \Ch(X^\pm) \dfn \C(X^\pm - h)
\end{equation*}
is of special importance in our data reduction approach.
As we will see in \cref{ex:SVM}, $\Ch(X^\pm)$ can be the entire space $H$.
(More precisely, assuming that $X^\pm - h \ne \set{0_H}$,
\cref{lem:propertiesConeC}(4) gives $\Ch(X^\pm) = H$
if and only if $0_H \in \tint \conv(-(X^- - h)  \cup (X^+ - h))$.)
We conclude that the cones $\Ch(X^\pm)$ and $\Ch(X^\pm)^*$
as well as the reduced datasets $X^\pm\CScal$ and $X^\pm\CWEff$
(and their cardinalities) depend on $h$.

\begin{example}
  \label{ex:SVM}
  Consider a hyperplane $L \dfn H^=(w, b)$ in $H = \R^2$
  that strictly separates the datasets $X^+$ and~$X^-$,
  i.e., $w \in \Wpm1$.
  For an illustration, see \cref{fig:SVM} where $L$ is actually
  the maximum-margin hyperplane, i.e., $(w, b) = (w^*, b^*)$.
  \begin{enumerate}[Case 1.]
  \item The origin $0_H$ lies in $\tint \conv(\SD)$, and so $0_H \notin \Hpm0$.
    According to \cref{lem:propertiesConeC}, $\C(X^\pm) = H$,
    $\C(X^\pm)^* = \set{0_H}$ and $\tint \C(X^\pm)^* = \0$.
    Furthermore, we have $X^+\CWEff = X^+ = X^+ \cap P^+\CWEff$,
    $X^+\CScal = X^+ \cap \tbd P^+$, and
    $X^\pm \cap H^=(w, b+1) = \SV^+(w)$.
    This case is illustrated in the top row of \cref{fig:SVM}.
  \item The origin $0_H$ lies on $L$
    and in particular belongs to $\Hpm1$,
    hence $\C(X^\pm)$ is nontrivial and pointed
    while $\C(X^\pm)^*$ is nontrivial and solid
    (by \cref{lem:propertiesConeC}).
    In addition, $X^+\CWEff$ consists of four points (limegreen), and
    $X^+\CScal = X^+ \cap P^+\CWEff
    = X^+ \cap H^=(w, b+1) = \SV^+(w)$
    (circled limegreen points).
    This case is illustrated in the middle row of \cref{fig:SVM}.
  \item Here we also have $0_H \in L \cap \Hpm1$
    but $0_H$ lies farther away from the datasets $X^+$ and $X^-$.
    Similar to Case~2, $\C(X^\pm)$ is nontrivial and pointed
    while $\C(X^\pm)^*$ is nontrivial and solid
    (again by \cref{lem:propertiesConeC}).
    Furthermore, $X^+\CWEff$ consists of seven points (limegreen),
    $X^+\CScal = X^+ \cap P^+\CWEff$ (circled limegreen points),
    and $X^+ \cap H^=(w, b+1) = \SV^+(w)$.
    This case is illustrated in the bottom row of \cref{fig:SVM}.
  \end{enumerate}
  \begin{figure}
    \centering
    \scalebox{0.395}{\input{fig_5.TpX}}
    \caption{The three cases of \cref{ex:SVM}.}
    \label{fig:example}
  \end{figure}
\end{example}

\begin{theorem}[Data Reduction Theorem for Shifted Datasets]
  \label{th:WEFF_CX+X-Shift}
  Let $w^*$ be the solution of \SVMW.
  Consider any shift vector $h \in H$ and any datasets
  $\Omega_h^\pm \subseteq X^\pm - h$ that contain the shifted support vectors,
  \begin{equation*}
    \SV^\pm(w^*) - h \subseteq \Omega_h^\pm,
  \end{equation*}
  where $\SV^\pm(w^*)$ is based on the original datasets $X^\pm$.
  Then, the following SVM type problems are equivalent:
  \begin{itemize}
  \item \eqref{SVM} based on the datasets $X^+$ and $X^-$,
  \item \SVMW.
  \item \SVMP{\Wpmh1},
  \item \SVMP{\W(\Omega_h^\pm, 1)},
  \item \eqref{SVM} based on the reduced and shifted datasets
    $\Omega_h^+$ and $\Omega_h^-$.
  \end{itemize}
\end{theorem}

\begin{proof}
  This follows immediately from \cref{lem:widehatW},
  \cref{th:reduction_2} and the facts related to data shifts
  discussed at the beginning of \cref{sec:data_shifts}.
\end{proof}

\begin{remark}
  In general, our data reduction approach via multi-objective optimization
  benefits from a ``small'' pointed cone $\Ch(X^\pm)$,
  and thus a ``large'' solid dual cone $\Ch(X^\pm)^*$.
  In this situation, we can expect better data reduction.
  Suppose for simplicity that $h = 0_H$.
  Ideally, the reduced datasets would consist only of the support vectors
  in $\SV^\pm(w^*)$, where $w^*$ solves \SVMW.
  This would make the construction of the maximum-margin hyperplane very easy.
  For some fixed datasets $X^\pm$ (possibly shifted),
  under the assumption that $C = \C(X^\pm)$ is nontrivial and pointed,
  we have
  \begin{align*}
    \SV^\pm(w^*) \subseteq \SVC^\pm \subseteq
    \bigcup_{w \in C \without{0_H}} \SV^\pm(w) =
    X^\pm\CScal = X^+ \cap P^+\CWEff \subseteq
    (\tbd P^\pm) \cap X^\pm\CWEff \subseteq X^\pm\CWEff.
  \end{align*}
  In practice, one can observe that these supersets of $\SV^\pm(w^*)$
  often consist of much fewer points than the initial datasets $X^\pm$
  (respectively, the shifted datasets $X^\pm - h$).
  In our reduction approach, we consider not only
  support vectors generated from the optimal normal vector $w^*$,
  but also other potentially ``good'' support vectors
  generated from normal vectors $w$ in $\Wpm1 \cap C$ or in $C \without{0_H}$.
  This could be of great interest for SVM problems
  based on slightly modified datasets.
  It is particularly interesting in the context of incremental or decremental
  SVM theory (see \cite{Cauwenberghs2000}) and is a topic for future research.
\end{remark}

Finally, we would like to highlight an algorithm
that can effectively determine an adequate shift vector
when a strict separating normal $w \in W(X^{\pm}, 1)$ is known.

\begin{algorithm}
  \label{alg:determine_h_variant1}
  \caption{Computing a shift vector $h \in H$
    from a strict separating normal}
  \KwIn{Data points of class 1 in $X^+$
    and data points of class 2 in $X^-$ such that $\Wpm1 \ne \0$.}
  \textbf{Step 1:} Take a strict separating normal $w \in \Wpm1$
  and compute the support vectors $\SV^\pm(w)$\;
  \textbf{Step 2:} Choose convex combinations
    $x^+ \in \conv(\SV^+(w))$ and $x^- \in \conv(\SV^-(w))$\;
  \textbf{Step 3:} Put $h \dfn \frac12 (x^+ + x^-)$\;
  \KwOut{The shift vector $h$.
  }
\end{algorithm}

For any pair of subsets $M^\pm \subseteq X^\pm$
with $M^+ \cup M^- = \defset{x_i}{i \in I}$, $I \subseteq \Im$,
it will be convenient to introduce the shift-dependent map
$\F_h(M^\pm) \in L(H,\R^{|I|})$ by $\F_h(M^\pm) w \dfn \F(M^\pm - h) w$
and the shift-dependent finitely generated cone
$\Ch(M^\pm) \dfn \C(M^\pm - h)$.
The shift-dependent transpose map $\F_h(M^\pm)\tp \in L(\R^{|I|}, H)$
is given by
\begin{equation*}
  \F_h(M^\pm)\tp \alpha =
  \F(M^\pm - h)\tp \alpha = \sum_{i \in I} \alpha_i y_i (x_i - h).
\end{equation*}
Clearly, we have $\F_{0_H}(M^\pm) = \F(M^\pm)$
and $\F_{0_H}\tp(M^\pm) = \F\tp(M^\pm)$
as well as $\C_{0_H}(M^\pm) = \C(M^\pm)$.

\subsection{Linear classifiers}
\label{sec:linear_classifier}

As already mentioned in \cref{sec:SVMs},
using the optimal parameters $(w^*, b^*)$ of \eqref{SVM}
(for the original datasets $X^+$ and $X^-$), one has the linear classifier
\begin{equation*}
  x \mapsto f_{w^*, b^*}(x) = \sign(\prodH{w^*}{x} - b^*).
\end{equation*}
Equivalently, one can solve \eqref{SVM_primal_h} or \eqref{SVM_dual_h}
to obtain a solution ($\alpha^*, b^*$) and the associated linear classifier
\begin{equation*}
  x \mapsto f_{\alpha^*, b^*}(x) =
  \sign(\prodH{F\tp \alpha^*}{x} - b^*) =
  \sign\bigl( \tsum_{i \in \Im}\alpha^*_i y_i \prodH{x_i}{x} - b^* \bigr).
\end{equation*}

Due to our data reduction approach and the reasons
described in \cref{sec:data_shifts}
for an adequate location of the origin in $H$,
we are interested in solving \eqref{SVM}
based on the shifted datasets $X^+ - h$ and $X^- - h$
with a suitable shift vector $h \in H$.
The solution of this problem, denoted by $(w^*_h, b_h^*)$,
can be used to determine a linear classifier
for the original SVM problem \eqref{SVM}
(based on the datasets $X^+$ and $X^-$).
More precisely, the linear classifier is then given by
\begin{equation*}
  x \mapsto f_{w^*, b^*}(x) = \sign(\prodH{w^*}{x} - b^*)
\end{equation*}
with
\begin{equation*}
  w^* \dfn w^*_h \qtextq{and}
  b^* \dfn b_h^* + \prodH{w^*_h}{h}.
\end{equation*}
Note that, for any ${\sim} \in \set{\le, =, \ge}$ and $x \in H$, we have
\begin{equation*}
  \prodH{w^*_h}{x - h} \sim b^*_h \iff
  \prodH{w^*_h}{x} \sim b^*_h + \prodH{w^*_h}{h} \iff
  \prodH{w^*}{x} \sim b^*.
\end{equation*}
Equivalently, one can now solve \eqref{SVM_primal_h} or \eqref{SVM_dual_h}
based on the shifted datasets $X^+ - h$ and $X^- - h$
to obtain a solution ($\alpha_h^*, b_h^*$) and the associated classifier
\begin{equation*}
  x \mapsto f_{\alpha^*, b^*}(x) =
  \sign(\prodH{\F_h(X^\pm)\tp \alpha^*}{x} - b^*) =
  \sign\bigl( \tsum_{i \in \Im} \alpha^*_i y_i \prodH{x_i - h}{x} - b^* \bigr)
\end{equation*}
with
\begin{equation*}
  \alpha^* \dfn \alpha_h^* \qtextq{and}
  b^* \dfn b_h^* + \prodH{\F_h(X^\pm)\tp \alpha_h^*}{h} =
  b_h^* + \sum_{i \in \Im}(\alpha^*_h)_i y_i \prodH{x_i - h}{h}.
\end{equation*}

\subsection{Formulation of the VODRA and  MODRA algorithms}

We are now ready to propose algorithmic formulations of the
\emph{Vector Optimization Data Reduction Approach (VODRA)} and of the
\emph{Multi-Objective Optimization Data Reduction Approach (MODRA)}
based on the theory developed in the preceding sections.
These formulations are specified as \cref{alg:VODRA,alg:MODRA}, respectively.

\begin{algorithm}
  \label{alg:VODRA}
  \caption{Vector Optimization Data Reduction Approach (VODRA) for SVMs}
  \KwIn{Data points of class 1 in $X^+$ and
    data points of class 2 in $X^-$ such that $\Wpm1 \ne \0$.}
  \textbf{Step 1:} Determine a suitable shift vector $h \in H$
  such that $\Ch(X^\pm)$ is pointed\;
  \textbf{Step 2:} Compute reduced datasets $R^\pm \subseteq X^\pm \without{h}$
  such that $\SR \ne \{h\}$ and $\Ch(R^\pm) = \Ch(X^\pm)$\;
  \textbf{Step 3:} Choose $c \in \Ch(R^\pm) \without{0_H}$
  and compute an enumeration $\set{x_{j_1}, \dots, x_{j_{l^+}}}$ of $X^+$
  (with $l^+ \dfn \card{X^+}$)
  and an enumeration $\set{x_{k_1}, \dots, x_{k_{l^-}}}$ of $X^-$
  (with $l^- \dfn \card{X^-}$) such that
  $$
  \prodH{c}{x_{j_1} - h} \le \dots \le \prodH{c}{x_{j_{l^+}} - h} \qtextq{and}
  \prodH{c}{x_{k_1} - h} \ge \dots \ge \prodH{c}{x_{k_{l^-}} - h};
  $$
  \\
  \textbf{Step 4:} Apply the
  \emph{Vector Optimization Data Reduction Approach}: \\
  $X^+_{\WEff}(h) \gets
  \GYM(\set{x_{j_1} - h, \dots, x_{j_{l^+}} - h},
  \set{0_H} \cup \tint \Ch(R^\pm)^*)$, \\
  $X^-_{\WEff}(h) \gets
  \GYM(\set{x_{k_1} - h, \dots, x_{k_{l^-}} - h},
  \set{0_H} \cup {-\tint \Ch(R^\pm)^*})$\;
  \vskip1pt
  \textbf{Step 5:} Solve \eqref{SVM} based on the reduced datasets
  $X^+_{\WEff}(h)$ and $X^-_{\WEff}(h)$ to obtain an optimal solution
  $(w^*_h, b^*_h) \in H \x \R$\;
  \textbf{Output:} The solution $(w^*, b^*)$ of \eqref{SVM}
  based on the original datasets $X^+$ and $X^-$, with
  $$
  w^* \dfn w_h^* \quad \text{and} \quad b^* \dfn b^*_h + \prodH{w^*_h}{h},
  $$
  and the associated linear classifier:
  $$
  x \mapsto f_{w^*, b^*}(x) = \sign(\prodH{w^*}{x} - b^*).
  $$
\end{algorithm}

As mentioned, the shift vector $h \in H$ in Step 1 of \cref{alg:VODRA}
can be computed by \cref{alg:determine_h_variant1} so that
$h \in \Hpm1$ and $\Ch(X^\pm)^*$ is a ``large'' cone,
while $R^\pm$ in Step 2 can be chosen as the sets from \cref{ex:ExtremalRays}
based on the generators of the extremal rays of $\Ch(X^\pm)$.

\begin{remark}
  \label{rem:VODRA}
  In \cref{alg:VODRA}, consider $H = \R^n$ and apply Steps 1 and 2.
  Then, the data reduction in Steps 3 and 4 of \cref{alg:VODRA}
  has (output-sensitive) worst-case complexity
  \begin{equation*}
    O(m (n + \log m + n r m^*)),
  \end{equation*}
  where $r = \card\SR$ and $m^* \dfn \card{X^+_{\WEff}(h) \cup X^-_{\WEff}(h)}$.
  Indeed, for any $x \in X$, the value $\prodH{c}{x_{j_1} - h}$
  can be computed in $O(n)$.
  Thus, one needs $O((l^+ + l^-) n) = O(m n)$
  for the precalculation of the $m$ values of the sorting phase.
  It is well-known that the sorting of $l$ values
  can be done in $O(l \log l)$.
  Consequently, Step 3 of \cref{alg:VODRA} has the worst-case complexity
  \begin{equation*}
    O(m n) + O(l^+ \log l^+) + O(l^- \log l^-) \le O(m (n + \log m)).
  \end{equation*}
  According to \cref{rem:complexityGYmethod},
  Step 4 of \cref{alg:VODRA} has worst-case complexity
  \begin{equation*}
    O((n r) l^+ \card{X^+_{\WEff}(h)}) +
    O((n r) l^- \card{X^-_{\WEff}(h)}) \le O(n r m m^*),
  \end{equation*}
  taking into account that the comparison of two elements in $H$
  w.r.t.\ $\C(R^\pm)^*$ has complexity $O(n r)$.
\end{remark}

\begin{algorithm}
  \label{alg:MODRA}
  \caption{Multi-Objective Optimization Data Reduction Approach
    (MODRA) for SVMs}
  \KwIn{Data points of class 1 in $X^+$ and
    data points of class 2 in $X^-$ such that $\Wpm1 \ne \0$.}
  \textbf{Step 1:} Determine a shift vector $h \in H$ such that
  $\Ch(X^\pm)$ is pointed\;
  \textbf{Step 2:} Compute reduced datasets $R^\pm \subseteq X^\pm \without{h}$
  such that $\SR \ne \set{h}$ and $\Ch(R^\pm) = \Ch(X^\pm)$\;
  \textbf{Step 3:} Choose $\beta \in \Rrpz$ and compute
  an enumeration $\set{x_{j_1}, \dots, x_{j_{l^+}}}$ of $X^+$
  (with $l^+ \dfn \card{X^+}$) and
  an enumeration $\set{x_{k_1}, \dots, x_{k_{l^-}}}$ of $X^-$
  (with $l^- \dfn \card{X^-}$) such that
  \begin{align*}
  \prodr{\beta}{\F_h(R^\pm)(x_{j_1} - h)} &\le \dots \le
  \prodr{\beta}{\F_h(R^\pm)(x_{j_{l^+}} - h)}, \\
  \prodr{\beta}{\F_h(R^\pm)(x_{k_1} - h)} &\ge \dots \ge
  \prodr{\beta}{\F_h(R^\pm)(x_{k_{l^-}} - h)};
  \end{align*}
  \\
  \textbf{Step 4:} Apply the
  \emph{Multi-Objective Optimization Data Reduction Approach}: \\
  $X^+_{\WEff}(h) \gets
  \GYM(\set{\F_h(R^\pm)(x_{j_1} - h), \dots,
    \F_h(R^\pm)(x_{j_{l^+}} - h)}, \set{0_{\R^r}} \cup \tint\Rrp)$, \\
  $X^-_{\WEff}(h) \gets
  \GYM(\set{\F_h(R^\pm)(x_{k_1} - h), \dots,
    \F_h(R^\pm)(x_{k_{l^-}} - h)}, \set{0_{\R^r}} \cup {-\tint\Rrp})$\;
  $I(h) \gets \defset{j \in \Im}{x_j \in X^+_{\WEff}(h) \cup X^-_{\WEff}(h)}$; \\
  \vskip1pt
  \textbf{Step 5:} Solve \eqref{SVM_primal_h} or \eqref{SVM_dual_h}
  and construct the solution of \eqref{SVM_primal_h})
  based on the reduced datasets $X^+_{\WEff}(h)$ and $X^-_{\WEff}(h)$
  to obtain an optimal solution
  $(\alpha^*_h, b^*_h) \in \R_+^{\card{I(h)}} \x \R$\;
  \textbf{Output:} The solution $(\alpha^*, b^*)$ of \eqref{SVM_primal_h}
  based on the original datasets $X^+$ and $X^-$, with
  $$
  \alpha^* \dfn \alpha_h^* \qtextq{and}
  b^* \dfn b_h^* + \sum_{i \in I(h)}(\alpha_h^*)_i y_i \prodH{x_i - h}{h}
  $$
  and the associated linear classifier
  $$
  x \mapsto f_{\alpha^*, b^*}(x)
  =
  \sign\bigl( \tsum_{i \in I(h)}(\alpha^*)_i y_i \prodH{x_i - h}{x} - b^* \bigr).
  $$
\end{algorithm}

\begin{remark}
  \label{rem:MODRA}
  In \cref{alg:MODRA}, consider $H = \R^n$ and apply Steps 1 and 2.
  We have $\Ch(X^\pm) = \Ch(R^\pm) = \F_h(R^\pm)\tp[\Rrp]$
  and $\Ch(X^\pm)^* = \Ch(R^\pm)^* = \Inv{\F_h(R^\pm)}[\Rrp]$
  as well as $\tint \Ch(R^\pm)^* = \Inv{\F_h(R^\pm)}[\tint\Rrp]$.
  Then, the data reduction in Steps 3 and 4 of \cref{alg:MODRA}
  has (output-sensitive) worst-case complexity
  \begin{equation*}
    O(m (n r + \log m + r m^*)),
  \end{equation*}
  where $m^* \dfn \card{X^+_{\WEff}(h) \cup X^-_{\WEff}(h)}$.
  Indeed, for any $x \in X$, the value
  \begin{equation*}
    \prodr{\beta}{\F_h(R^\pm)(x - h)} =
    \sum_{\sd_i \in \SR} \prodH{\sd_i}{x - h}
  \end{equation*}
  can be computed in $O(n r)$. Moreover, one needs
  $O((l^+ + l^-) n r) = O(m n r)$
  for the precalculation of the $r$ values for the sorting phase.
  Step 3 of \cref{alg:MODRA} admits the worst-case complexity
  \begin{equation*}
    O(m n r) + O(l^+ \log l^+) + O(l^- \log l^-) \le O(m (n r + \log m)).
  \end{equation*}
  Using the facts in \cref{rem:complexityGYmethod},
  Step 4 of \cref{alg:MODRA} has the worst-case complexity
  \begin{equation*}
    O(r l^+ \card{X^+_{\WEff}(h)}) +
    O(r l^- \card{X^-_{\WEff}(h)}) \le O(r m m^*),
  \end{equation*}
  taking into account that for the comparison of two elements in $\R^r$
  w.r.t.\ $\Rrp$, one needs $O(r)$ operations.
  Asymptotically we obtain (by ignoring linear or quasilinear complexity terms)
  the fraction of the worst-case complexities
  for Steps 3 and 4 of \cref{alg:VODRA} (numerator)
  and of \cref{alg:MODRA} (denominator) by
  \begin{equation*}
    \frac{m (n + \log m + n r m^*)}{m (n r + \log m + r m^*)}
    \sim \frac{m n r m^*}{m n r + m r m^*}
    = \frac{n m^*}{n + m^*} \enifed \eta(n, m^*).
  \end{equation*}
  Note that we have $\eta(n, m^*) > 1$ if $n, m^* \ge 3$ and,
  in particular, $\eta(n, m^*) \gg 1$ if $n$ and $m^*$ are large.
  This result suggests that \cref{alg:MODRA} is preferable to \cref{alg:VODRA}.
\end{remark}

\begin{proposition}
  Suppose that $\Wpm1 \ne \0$. Then, the following assertions are valid:
  \begin{enumerate}
  \item \Cref{alg:VODRA} computes a solution of \eqref{SVM}.
  \item \Cref{alg:MODRA} computes solutions of \eqref{SVM_primal_h}
    and \eqref{SVM_dual_h}.
  \end{enumerate}
\end{proposition}

\begin{proof}
  Let us consider each step of \cref{alg:VODRA,alg:MODRA} in more detail.

  \textbf{Step 1:} We need to determine a suitable shift vector $h \in H$
  such that $\Ch(X^\pm)$ is pointed.
  Note that $\set{0_H} \ne \SD$ since $\Wpm1 \ne \0$,
  and so $\Ch(X^\pm)$ is nontrivial.
  Here, we can optionally use \cref{alg:determine_h_variant1}
  to obtain some adequate $h \in \Hpm1$.

  \textbf{Step 2:} We choose $R^\pm \subseteq X^\pm \without{h}$
  such that $\SR \ne \{h\}$ and $\Ch(R^\pm) = \Ch(X^\pm)$.
  Define the shifted datasets $\hat R^\pm \dfn R^\pm - h$
  and $\hat X^\pm \dfn X^\pm - h$. Then,
  $\hat R^\pm \subseteq \hat X^\pm \without{0_H}$ such that
  $\hat R^+ \cup \hat R^- \ne \0$ and
  $\Ch(R^\pm) = \C(\hat R^\pm) = \C(\hat X^\pm) = \Ch(X^\pm)$.

\textbf{Steps 3 and 4:} Let us denote
  \begin{equation*}
    \hat X^\pm\CWEff \dfn \WEff(\hat X^\pm \mid \idH, \pm \C(\hat X^\pm)^*)
    \qtextq{and}
    \hat X^\pm\RWEff \dfn \WEff(\hat X^\pm \mid \F(\hat R^\pm), \pm \Rrp),
  \end{equation*}
  where $r \dfn \card\SR = \card{\hat R^+ \cup \hat R^-} \in \Im$.
  Applying \cref{prop:Xpm_WEFF_Scal}(2)
  (for $\hat X^\pm$ in the role of $X^\pm$,
  and $\hat R^\pm$ in the role of $R^\pm$),
  we have $\hat X^\pm\RWEff = \hat X^\pm\CWEff$.

  To compute $\hat X^\pm\CWEff$, we apply in Steps 3 and 4 of \cref{alg:VODRA}
  the Graef--Younes method with presorting
  to the cone $\set{0_H} \cup \pm \tint \Ch(R^\pm)^*
  = \set{0_H} \cup \pm \tint \C(\hat R^\pm)^*$,
  $f = \idH$ and $\Omega = \hat X^\pm$.
  For the required strictly $\pm \C(\hat R^\pm)^*$-increasing function,
  one can take any linear function $\prodH{\pm c}{}$ with
  $c \in \C(\hat R^\pm)^{**} \without{0_H}
  = \C(\hat R^\pm) \without{0_H} = \Ch(R^\pm) \without{0_H}$.

  To compute $\hat X^\pm\RWEff$, we apply in Steps 3 and 4 of \cref{alg:MODRA}
  the Graef--Younes method with presorting
  to the cone $\set{0_{\R^r}} \cup \pm \tint \Rrp$,
  $f = \F(\hat R^\pm) = \F_h(R^\pm)$ and $\Omega = \hat X^\pm$.
  For the required strictly $\pm \Rrp$-increasing function,
  one can take any linear function $\prodr{\pm c}{}$ with $c \in \Rrpz$.

  Thus, after Step 4 of \cref{alg:VODRA}
  we have $X^\pm_{\WEff}(h) = \hat X^\pm\CWEff$
  (where $X^\pm_{\WEff}(h)$ is generated in Step 4),
  while after Step 4 of \cref{alg:MODRA}
  we have $X^\pm_{\WEff}(h) = \hat X^\pm\RWEff$
  (where $X^\pm_{\WEff}(h)$ is generated in Step 4).

  \textbf{Step 5:} By \cref{th:WEFF_CX+X-Shift}
  applied to $\Omega^\pm_h \dfn \hat X^\pm\CWEff$
  (which contains $\hat X^\pm\CScal \supseteq \SV^\pm(w^*) - h$),
  the following SVM type problems are equivalent:
  \begin{itemize}
  \item \eqref{SVM} based on the datasets $X^+$ and $X^-$,
  \item \SVMW,
  \item \SVMP{\W(\hat X^\pm\CWEff, 1)},
  \item \eqref{SVM} based on the dataset
    $\hat X^+\CWEff$ and $\hat X^-\CWEff$.
  \item \eqref{SVM} based on the dataset
    $X^+_{\WEff}(h)$ and $X^+_{\WEff}(h)$.
  \end{itemize}
  Thus, in Step 5 we are able to solve a (primal or dual) SVM problem
  based on the reduced datasets $X^+\CWEff(h)$ and $X^-\CWEff(h)$
  using standard techniques.
  Of course, \cref{alg:VODRA} computes a solution of \eqref{SVM},
  while \cref{alg:MODRA} computes a solution
  of both \eqref{SVM_primal_h} and \eqref{SVM_dual_h}
  (note that $(w^*, b^*)$ with $w^* \dfn \F_h(X^+_{\WEff}(h))\tp \alpha^*$
  solves \eqref{SVM}).
  The linear classifier construction in the output of the algorithms
  is based on \cref{sec:linear_classifier}.
\end{proof}

\begin{example}
  \label{ex:ExtremalRays}
  Here we intend to provide an interesting example
  for the choice of the reduced datasets $R^\pm$
  in Step 2 of \cref{alg:VODRA,alg:MODRA}.
  Consider $H = \R^n$ and apply Step 1 of each algorithm.
  For any $i \in \Im$ define $I_R(i) \dfn
  \defset{k \in \Im}{y_k (x_k - h) \in \fgcone{y_i (x_i - h)}}$.
  Now consider the datasets
  \begin{equation*}
    M^\pm \dfn \defset{x_i}{\pm (x_i - h) \notin C_i}
    \subseteq X^\pm \without{h}
    \qtextq{where}
    C_i \dfn \cone\defset{\pm (x_j - h)}{j \in \Im \setminus I_R(i)}.
  \end{equation*}
  Then,
  \begin{equation*}
    \defset{\fgcone{\pm(x - h)}}{x \in M^\pm}
  \end{equation*}
  is the nonempty and finite family of extremal rays of $\Ch(X^\pm)$.
  Let us denote this family by $\set{R^1, \dots, R^r}$ (with $r \le m$).
  For any $j \in \Im[r]$, assuming $i \in \Im$
  with $y_i (x_i - h) \in R^j$ and $\card{I_R(i)} > 1$,
  we choose the point with the smallest norm among
  $y_k (x_k - h)$, $k \in I_R(i)$,
  as a representative of the extremal ray $R^j$.
  The final reduced datasets for Step 2 of
  \cref{alg:VODRA,alg:MODRA} are $R^\pm \dfn \hat R^\pm + h$,
  where $\hat R^\pm$ consists of exactly $r$ points $x_i - h$
  such that each signed data point $y_i (x_i - h)$
  belongs to exactly one extremal ray of $\Ch(X^\pm)$.
  This means that $r = |R^+| + |R^-| = |\hat R^+| + |\hat  R^-|$.
  Note that $R^+ = \0 \ne R^-$ or $R^- = \0 \ne R^+$ may occur.

  For a fixed dimension $n \in \N$,
  using a classical successive LP removal approach,
  one has a worst-case complexity given by
  \begin{equation*}
    m O(m) = O(m^2).
  \end{equation*}
  A practically well-established extension
  of the successive LP removal approach
  is given by Clarkson's algorithm \cite{clarkson1994more}
  with expected complexity
  \begin{equation*}
    O(m r).
  \end{equation*}

  An alternative approach for generating the sets $R^\pm$
  is based on a convex-hull construction.
  Let us describe it below in more detail.
  Since $\Ch(X^\pm)$ is pointed, there is
  \begin{equation*}
    c \in \Ch(X^\pm)^\# \dfn \defset{y \in \R^n}
    {\forall x \in \Ch(X^\pm) \without{0_H}\: \prodH{y}{x} > 0}
  \end{equation*}
  by the Krein--Rutman theorem (see \cite[Thm.\ 3.38]{Jahn2011}).
  Note that we have
  $\Ch(X^\pm)^\# = \tint \Ch(X^\pm)^* = \Inv{\F_h(X^\pm)}[\tint\Rmp]$
  if $\Ch(X^\pm)^*$ is solid and $h \notin X$, and moreover,
  $B \dfn \defset{x \in \Ch(X^\pm)}{\prodH{c}{x} = 1}$
  is a compact base of $\Ch(X^\pm)$, which in fact is a polytope in $H$.
  The extremal rays of $\Ch(X^\pm)$ are exactly generated
  by the extreme points (vertices) of $B$.
  In particular, we have
  \begin{equation*}
    B = \conv\Defset{\frac{y_i (x_i - h)}
      {\prodH{c}{y_i (x_i - h)}}}{x_i \in X \without{h}} =
    \conv\Defset{\frac{x_i - h}{\prodH{c}{x_i - h}}}{x_i \in X \without{h}}.
  \end{equation*}
  The extreme points of the latter set,
  which belongs to the hyperplane $\prodH{c}{x} = 1$,
  can be computed using Chazelle's convex-hull algorithm
  \cite{chazelle1993optimal} with complexity
  \begin{equation*}
    O(m \log m + m^{\flexp}).
  \end{equation*}
  Finally, the set of generators in $X^+ - h$ and $- (X^- - h)$
  of the extremal rays of $\Ch(X^\pm)$ is given by
  \begin{equation*}
    E \dfn \Defset{y_i (x_i - h)}
    {\frac{x_i - h}{\prodH{c}{x_i - h}} \text{ is an extreme point of } B}.
  \end{equation*}
  If some extreme ray of $\Ch(X^\pm)$ contains more than one element of $E$,
  then we take $y_i (x_i - h) \in E$ on this extreme ray with the smallest norm.
  Let us assume that $E$ is now given without redundant points.
  Then, we define
  \begin{equation*}
    R^\pm \dfn \defset{x_i}{\pm (x_i - h) \in E}.
  \end{equation*}
  According to \cref{rem:VODRA,rem:MODRA},
  we conclude that Steps 2--4 of \cref{alg:VODRA,alg:MODRA}
  have the respective (output-sensitive) worst-case complexities
  \begin{equation*}
    O(m^2 + n r m  m^*)
    \qtext{(for the successive LP removal approach)}
  \end{equation*}
  and
  \begin{equation*}
    O(m \log m + m^{\flexp} + n r m  m^*)
    \qtext{(for Chazelle's convex-hull approach)},
  \end{equation*}
  where $m^* = \card{X^+_{\WEff}(h) \cup X^-_{\WEff}(h)}$ as before.

  In the case that $\max\set{m^*, r} \le \sqrt{m}$,
  our data reduction approach
  (Steps 2--4 of \cref{alg:VODRA,alg:MODRA})
  has worst-case complexity $O(m^2)$ for the successive LP removal approach
  and $O(m^{\max\{\flexp, 2\}})$ for the convex-hull approach.

\pagebreak[1]

  To effectively compute the extremal vectors in $\Omega^\pm$ in practice
  (particularly when $m$ is large and $r \ll m$),
  one can use the parallel redundancy removal implemented in \emph{lrslib}
  (Lexicographic Reverse Search Library)
  by Avis and Jordan \cite{avis2025parallel}.
  Applied to the generators of $\Ch(X^\pm) = \cone(-(X^- - h) \cup X^+ - h)$,
  it computes a minimum representation
  via independent LP-based redundancy tests,
  and the remaining generators are exactly the extremal vectors.
  The implementation performs all computations in exact arithmetic,
  which requires the data points in $X^\pm - h$ to be rational vectors.
\end{example}

\section{Conclusion}
\label{sec:conclusion}

We have proposed discrete and corresponding continuous
linear multi-objective optimization methods
for reducing the number of data points
while retaining those essential to obtaining an optimal solution
to the primal or dual support vector machine (SVM) problem.
In particular, we have derived the
\emph{Multi-objective Optimization Data Reduction Approach (MODRA)} and the
\emph{Vector Optimization Data Reduction Approach (VODRA)}
for hard-margin linear SVMs. Each of these novel approaches,
based on tools from multi-objective and vector optimization,
provides exact, solution-preserving data reduction.

MODRA and VODRA rely on appropriately shifting the dataset.
Finding a suitable shift vector may itself be challenging;
however, in some settings a good estimate may already be available,
for example, from a strict separation obtained at an earlier stage.
The approaches may also be especially useful when the dataset grows over time,
since data reduction can help limit the size of the problem that must be solved.

Several directions for future research follow from this work.
These include developing data reduction methods
that do not depend on shifting the data,
extending the proposed approaches to soft-margin linear SVMs,
and investigating nonlinear hard-margin and soft-margin SVMs
based on kernel functions.
It would also be valuable to study incremental, decremental,
and dynamic SVMs in streaming settings
(see, e.g., \cite{Cauwenberghs2000,ISVM2007}),
where the model is updated as data arrive or change.
In particular, future work could examine how the proposed reduction methods
can be incorporated into SVM-based learning over time.

\bibliographystyle{siam}
\bibliography{references.bib}

\end{document}